\documentclass[11pt]{amsart}

\usepackage{amsmath, amssymb, amsfonts, amsthm, mathtools}
\usepackage{mathrsfs}
\usepackage{bbm}
\usepackage{graphicx}
\usepackage[hidelinks]{hyperref}
\usepackage{xcolor}
\usepackage{mdframed}
\usepackage{tcolorbox}
\usepackage{tikz}
\usetikzlibrary{matrix}
\usepackage{enumerate}
\usepackage{enumitem}
\usepackage{framed}
\usepackage{lipsum}
\usepackage{amsrefs}
\usepackage{times}
\usepackage{xifthen}
\usepackage[margin=1in]{geometry}

\numberwithin{equation}{section}

\newcommand{\R}{\mathbb{R}}

\newcommand{\Z}{\mathbb{Z}}
\newcommand{\N}{\mathbb{N}}

\newcommand{\E}{\mathbb{E}}
\newcommand{\bP}{\mathbb{P}}

\renewcommand{\l}{\left}
\renewcommand{\r}{\right}

\newcommand{\Ind}{\mathbbm{1}}

\newcommand{\F}{\mathscr{F}}

\newcommand{\wl}{w^{(L)}}

\newcommand{\wrl}{w^{(\rho,\,L)}}
\newcommand{\wrh}{w^{(\rho,\, L)}}
\newcommand{\wln}{w^{(L,\, n)}}

\newcommand{\ur}{u^{(\rho)}}

\newcommand{\pl}{p^{(L)}}

\newcommand{\A}{\mathcal{A}}

\newcommand{\C}{\mathcal{C}}

\newcommand{\wA}{\mathscr{A}}
\newcommand{\wB}{\mathscr{B}}
\newcommand{\wC}{\mathscr{C}}

\newcommand{\be}{\begin{equation}}
\newcommand{\ee}{\end{equation}}

\newcommand{\bes}{\begin{equation*}}
\newcommand{\ees}{\end{equation*}}

\newcommand{\bean}{\begin{eqnarray*}}
\newcommand{\eean}{\end{eqnarray*}}

\newtheorem{theorem}{Theorem}[section]

\newtheorem{lem}[theorem]{Lemma}
\newtheorem{prop}[theorem]{Proposition}

\theoremstyle{definition}

\newtheorem{assums}[theorem]{Assumptions}

\newtheoremstyle{myremark}
  {3pt}   
  {3pt}   
  {\normalfont} 
  {}      
  {\bfseries} 
  {.}     
  { }     
  {}      

\theoremstyle{myremark}
\newtheorem{remark}[theorem]{Remark}
\newtheorem{remarks}[theorem]{Remarks}

\title[Existence for multiplicative SHE]{Global existence for the multiplicative stochastic heat equation with superlinear drift}
\author{Mathew Joseph \and Shubham Ovhal}
\thanks{}

\address{Mathew Joseph\\ Statmath Unit\\ Indian Statistical Institute\\ 8th Mile Mysore Road\\ Bangalore 560059
} \email{m.joseph@isibang.ac.in}
\address{Shubham Ovhal\\ Statmath Unit\\ Indian Statistical Institute\\ 8th Mile Mysore Road\\ Bangalore 560059
} \email{rs\_math2104@isibang.ac.in}

\begin{document}
\maketitle

\begin{abstract}
We study the stochastic heat equation (SHE) with multiplicative white noise: $\partial_t u = \frac{1}{2}\partial_x^2u + b(u) +\sigma(u) \dot W$, on $\R$ with initial data $u_0$ that grows slower than every exponential. We show that if the drift $b$ is $u\log(1+u)$, then there exists a unique global mild solution $u_t(x)$ for fairly general functions $\sigma$, including globally Lipschitz $\sigma$. Our method shows that $u_t(x)$ agrees with a closely related SPDE, with high probability. The growth of the solution to this SPDE is then controlled by comparing it with an SPDE on a bounded domain whose growth is understood from our previous paper \cite{jose-ovha-she}. 

\end{abstract}

\section{Introduction}
Consider the stochastic heat equation
\be \tag{SHE} \label{eq:SHE}
    \partial_t u_t(x) = \frac{1}{2} \partial_x^2 u_t(x) + b(u_t(x)) + \sigma(u_t(x)) \dot W(t, x),\qquad t\ge 0, \, x\in \R.
\ee
with initial profile $u_0\ge 0$  and driven by space-time white noise $\dot W$. The noise $\dot W$ is a generalized, centered Gaussian random field on $\R_+\times\R$ specified by the covariance
\bes
    \text{Cov}\l[ \dot W(t,x),\, \dot W(s,y)\r] = \delta(t-s)\delta(x-y)
\ees
The drift $b$ is assumed to be non-negative and locally Lipschitz, satisfying some growth condition, and the noise coefficient $\sigma$ is assumed to be non-negative, locally Lipschitz, satisfying some growth and regularity condition. We also assume $b(0)=\sigma(0)=0$.


We say $u_t(x)$ is a global mild solution of \eqref{eq:SHE} if it solves the integral equation
\begin{align} \label{eq:mild}    
    u_t(x) &= (p_t * u_0)(x) +\int_0^t\int_\R p_{t-s}(y-x) b(u_s(y)) dyds + \int_0^t\int_\R p_{t-s}(y-x) \sigma(u_s(y)) W(dyds),
\end{align}
almost surely for all time $t\ge 0$ and $x\in\R$ (see \cite{wals}).  Here $p_t(y)$ is the Gaussian density 
\begin{align*}
    p_t(y) = \frac{1}{\sqrt{2\pi t}} e^{-\frac{y^2}{2t}}.
\end{align*}
We call the integral involving $b$ on the right-hand side of \eqref{eq:mild} the {\it drift term} and the stochastic integral the {\it noise term}. 

Define the space of functions of tempered growth
\begin{align*}
    C_{\text{tem}} = \l\{ f\in C(\R) \, \Bigg |\, \sup_{x\in\R} |f(x)|e^{-\lambda|x|} <\infty \text{ for every } \lambda>0 \r\}.
\end{align*}
For $f\in C_{\text{tem}}(\R)$ and any $\lambda>0$ define the semi-norm
\begin{align}\label{eq:tem:semino}
    \|f\|^{\text{tem}}_{\lambda} := \sup_{x\in\R} |f(x)|e^{-\lambda|x|} <\infty.
\end{align}

\begin{assums}\label{assuptions}
    We now make the assumptions on $u_0, b$ and $\sigma$ precise.
    \begin{enumerate}
    \item The initial profile $u_0\in C_{\text{tem}}(\R)$ and is non-negative. We also assume that $u_0$ is radially symmetric and non-decreasing on $[0, \infty)$ and satisfies the regularity
        \begin{align}\label{eq:ip:ass}
            |u_0(x) - u_0(y)|\lesssim e^{L} |x-y| \quad \text{for each } x, y\in[-L, L] \text{ and } L\ge 1.
        \end{align}
    \item We assume explicitly that the drift is 
    \be\label{eq:drift}
    b(x)= x\log(1+x).
    \ee
    \item The noise coefficient $\sigma$ is assumed to satisfy $\sigma(0)=0$ and
    \begin{align*}
        \l|\frac{\sigma(x)}{x}\r| \lesssim \log^{\eta}(1+x),
    \end{align*}
    for all $x\ge1$ and some fixed $0<\eta<\frac{1}{4}$. We further assume the regularity condition
    \begin{align} \label{eq:sigma:reg}
       \l| \sigma\l(x\r)-\sigma\l(y\r) \r|\lesssim \log^{\eta} (1 + L) |x-y|, \quad \text{for each } x, y\in[-L, L] \text{ and } L\ge1.
    \end{align}
\end{enumerate}
\end{assums}

With initial profiles taken from $C_{\text{tem}}(\R)$ we next prescribe the space in which we look for solutions. Define
\begin{align*}
    C^a_{\text{exp}} := \l\{ f(t,x)\in C(\R) \, \Bigg |\, \sup_{0\le t\le T,\,x\in\R} |f(t, x)|e^{-a|x|} <\infty \text{ for each } T\ge0 \r\},
\end{align*}
with the topology given by the obvious norm.

With all the assumptions in place, we state our main result:
\begin{theorem}\label{th:main}
    There exists a unique strong global mild solution to the equation \eqref{eq:SHE} within the class of functions $C^{8\log2}_{\text{exp}}$.
\end{theorem}

\begin{remarks}\leavevmode
\begin{enumerate}
    \item Due to Lemma \ref{lem:tem:reg} and Mueller's comparison principle \cite{muel}, Theorem \ref{th:main} in fact holds for any nonnegative $u_0\in C_{\text{tem}}(\R)$.
    \item Although we have chosen a specific $b$ the proof of the above theorem easily carries over to $b(x)= A |x|\log (B|x|+ C)$ for positive constants $A>0,\, B>0,\, C\ge1$. Thanks to the drift comparison theorem of \cite{geis-mant}, our result is applicable to the wider class of drifts $b$ which are non-negative, locally Lipschitz continuous, such that $b(0)=0$ and $b(x)\le Ax\log(B|x|+C)$. Note the lack of any further regularity conditions on $b$.
    \item The condition \eqref{eq:sigma:reg} is modelled after the regularity of $\sigma(x)=x\log^{\eta}(1+x)$. Compare with assumption $1.1(2)$ of \cite{jose-ovha-she}. In particular, any non-negative globally Lipschitz function $\sigma$ such that $\sigma(0)=0$ also satisfies our assumptions.
    \item The proof of Theorem \ref{th:main} shows that the solution exists in the space $C^{8\log2}_{\text{exp}}$. Furthermore it also shows that we can patch up the solutions on each interval $[0, T]$ to obtain a global strong mild solution on all of $[0, \infty)\times\R$. Uniqueness is also established in the same space $C^{8\log2}_{\text{exp}}$.
    \item The constant $8\log2$ in Theorem \ref{th:main} is an artifact of the proof. The choices made in the proof of the main theorem and the preceding sections show that it can be taken arbitrarily close to $\log 2$ from above. The methods of \cite{jose-ovha-she} use the levels $2^n$ in the proof of Theorem 1.1, which explains $\log 2$. 
\end{enumerate}
\end{remarks}

There has been considerable work investigating both the blowup and the existence of solutions to \eqref{eq:SHE} under various superlinear assumptions on $b$ and $\sigma$ on different domains. The overarching aim is to investigate whether the {\it infinite Osgood criterion}
\be \label{eq:inf:osg} \int_1^{\infty} \frac{dx}{b(x)} = \infty\ee
determines the existence of global solutions of \eqref{eq:SHE}, under varying conditions on $\sigma$. The paper \cite{dala-khos-zhan} considers $b(x)=O(|x|\log|x|)$ and $\sigma(x)=o(|x|\log^{\frac14}|x|)$ on bounded domains and show global existence. The subsequent papers \cite{foon-khos-nual-local, muel-91, shan-zhan-2, foon-nual, sali-2, sali, sali-crit, sali-zhan-2025, mile-sali, jose-ovha-she } consider \eqref{eq:SHE} with a variety of assumptions and show the existence of a global solution on a bounded domain. These papers show that drifts $b$ satisfying the infinite Osgood condition (along with some technical conditions) guarantee global existence of \eqref{eq:SHE} as long as $\left|\sigma(x)/x\right| \lesssim (b(x)/x)^{\frac14-\delta}$, where $\delta >0$ ({\it low noise condition}).  There are also a few papers that show existence for \eqref{eq:SHE} on unbounded domains; see for example \cite{sali-3, sali-4, shan-zhan, foon-khos-nual-exis, chen-foon-huan-sali, chen-huan}. Global existence for \eqref{eq:SHE} has been shown for all $b$ satisfying the infinite Osgood condition under two cases: (i) $\sigma$ satisfying the low noise condition, but only when $u_0\in L^p(\R) \cap L^{\infty}(\R)$ for some $p\ge 1$ (this excludes constant initial data for example); see \cite{chen-foon-huan-sali}, and (ii)  unbounded $u_0$ growing like $\sqrt{\log |x|}$ and $b$ satisfying \eqref{eq:inf:osg} among other conditions, but  $\sigma$ is a constant (see \cite{sali-4}). The complementary question of blowup has attracted considerable less attention; see \cite{muel-sowe, muel-00, bond-groi, foon-nual, foon-khos-nual, jose-ovha-she, sali-zhan}. In our earlier paper \cite{jose-ovha-she} we showed that \eqref{eq:inf:osg} is a necessary and sufficient condition for global existence in bounded domains provided we have the low noise condition and $\inf_{x\ge X} \sigma(x)>0$ for each $X>0$. Prior to that work this was only known for constant $\sigma$ (see \cite{foon-nual}). Similar questions have also been explored for other equations; see \cite{foon-nual-wave, balan-jime-sard} and the citations therein.


Our work was motivated by a recent result \cite{shan-zhan} which showed global existence for \eqref{eq:SHE} with similar assumptions on $b$ and $u_0$, but crucially assumed that $\sigma$ is {\it bounded}. The main contribution of this work is that we extend the global existence result of \cite{shan-zhan} to the entire low noise region $|\sigma(x)/x|\lesssim (b(x)/x)^{\frac14-\delta}$ satisfying an additional regularity assumption, for $b(x) \le Ax \log(B|x|+C)$. Extending this result to the entire region \eqref{eq:inf:osg} is left for future work.

As the paper is long and technical we describe the key ideas here. Let us consider \eqref{eq:SHE} but instead on a finite domain $[-L,L]$ with periodic boundary conditions. Let us call this solution $w^{(L)}$. Our prior work \cite{jose-ovha-she} shows that due to the low noise condition, the drift term dominates and $\sup_{x\in [-L,L]} w^{(L)}_t(x)$ behaves {\it somewhat} like the ODE: $dz/dt= z\log z$, whose solution is $z_t= \exp\left(e^t\log z_0\right)$. If the initial profile $w_0^{(L)}$ is the restriction of $u_0$ to $[-L,L]$ then it is very natural to expect that for each fixed time $T>0$, $\sup_{t\ge 0,\, x\in [-L,L]} w_t^{(L)}(x)$ is bounded by $\exp\left(C L\right)$ with high probability, where $C=C(T)$ is a large constant (recall that $u_0\in C_{tem}(\R)$ and so grows slower than exponentially, therefore $\log(\sup_{x\in [-L,L]}u_0(x)) =O(L)$). The larger the choice of $C(T)$ the larger is the probability. 

Instead of directly showing global existence of \eqref{eq:SHE} up to the fixed time $T$, we first show the global existence of a related SHE up to time $T$. Consider $\rho=\rho_{\A,\C}$, dependent on constants $\A,\,  \C \ge 1$, defined as
\begin{align}\label{eq:rho}
    \rho( x) := \exp \l( (\A|x|+\C) \r) - 1.
\end{align}
We truncate the equation \eqref{eq:SHE} with the function $\rho$ and consider the resulting equation:
\be \tag{SHE:$\rho$} \label{eq:SHE:rho}
    \partial_t \ur_t(x) = \frac{1}{2} \partial_x^2 \ur_t(x) + b\left(\ur_t(x)\wedge \rho( x)\right) + \sigma\left(\ur_t(x) \wedge \rho( x) \right) \dot W(t, x),\quad 0\le t\le T, \, x\in \R,
\ee
and initial profile $u_0^{(\rho)}\equiv u_0$. The choice of the truncation is motivated by what we expect the growth of $w^{(L)}$ in $[-L,L]$ to be.  It is easy to show the existence of \eqref{eq:SHE:rho} using standard methods. Next we consider $w^{(\rho, L)}$ (defined precisely in \eqref{eq:w_t}), which is somewhat similar (but not exactly) to $u^{(\rho)}$ on $[-L,L]$ with periodic boundary conditions. We show that with {\it high} probability, for all $L\ge 1$, $u^{(\rho)}_t(x)$ is {\it close} to $w^{(\rho, L)}_t(x)$ for all $t\le T$ and $x\in \left[-\frac{L}{4}, \frac{L}{4}\right]$. Moreover by our earlier argument, by choosing $\A,\,\C$ large, we can show that with very {\it high} probability $w_t^{(\rho, L)}(x)$ does not reach $\frac12\rho(x)$ in the interval $\left[-\frac{L}{4},\, \frac{L}{4}\right]$ up to time $T$. As $u^{(\rho)}$ is close to $w^{(\rho, L)}$ in $[0,T]\times \left[-\frac{L}{4},\, \frac{L}{4}\right]$, $u^{(\rho)}$ does not reach $\rho$ in this space time region. The conclusion of our arguments is that for each fixed $\epsilon>0$ one can choose $\A, \C$ large enough so that with probability at least $1-\epsilon$ the random field $u^{(\rho)}_t(x)$ does not reach $\rho(x)$ at any point $x\in \R$ and $t\le T$. In other words, $u^{(\rho)}$ does not feel the truncation up to time $T$. This necessarily implies the existence of $u$ up to time $T$.



The novelty of our result lies in the unboundedness of the noise coefficient $\sigma$, the initial profile and the domain. All previous global existence results require one of the these to be bounded. As mentioned earlier, the paper \cite{shan-zhan} consider similar $b$ and $u_0$, but bounded $\sigma$. They establish the existence of weak solution using a modified Gronwall inequality, and then show pathwise uniqueness to establish a strong solution. The weights they use for the weighted norms of the moments are similar to \eqref{eq:rho}. However, it is not clear that their approach will work in further generality as the modified Gronwall inequality is specific to $b(x)=x\log x$.
In contrast, we adopt a more direct approach which makes it clear why the solution grows like $\rho(x)$ at any fixed time. We also believe our approach can be used to show existence for $b$ which grow faster than $x\log x$.

The paper's layout is described next. In Section 2, we establish the existence of $\ur$ solving \eqref{eq:SHE:rho} and derive its moments. In Section 3, the random field $\wrh$ on the bounded domain $[-L, L]$ is defined, and its moments are found. An explicit control on the moments of the difference between $\ur$ and $\wrh$ is given in Section 4. In Section 5 we give continuity estimates for $\ur$ and $\wrh$, and then show that they are close with high probability. The growth of $\wrh$ is described in Section 6. In the last Section, the main theorem is proved by interlacing the growth of $\wrh$ with $\ur$. The appendix contains some auxiliary results which are needed in the proof of the main Theorem.

\subsection{Notation} $C$ will denote positive constants which might change from line to line. For functions $f, g$ we write $f\lesssim g$ for an inequality of the form $f(x)\le C g(x)$ valid for all $x$, for some constant $C>0$. We write $f\lesssim_{p,q,\cdots}g$ if the constant $C$ depends on parameters $p, q,\cdots$. For a random variable $X$ and $p>0$ we define $\|X\|_p = \E(|X|^p)^{1/p}$.

\section{Existence of Truncated Solutions $u^{(\rho)}$}
We begin by establishing the existence of the mild solution $\ur$ of \eqref{eq:SHE:rho} up to a fixed time $T$. As a byproduct, we will obtain that the moments of $\ur$ are growing at most exponentially in $|x|$. We will define a new norm on random fields inspired by \cite{foon-khos-09,conu-khos}, but our norm will differ from theirs in that we will only take a supremum over a finite time horizon $0\le t\le T$.

Given positive constants $\wA$, $\wB$ and $\wC$, define the weight function $\psi=\psi_{\wA, \wB, \wC}$
\begin{align}\label{eq:psi}
    \psi(t, x) := \exp\l((\wA |x| + \wC) e^{\wB t}\r).
\end{align}
For $k\in \N$, we consider the following norm on random fields $f(t, x)$ indexed by $0\le t\le T, \, x\in\R$ 
\begin{align}\label{def:wt:norm}
    \l\| f \r\|_{T, k} := \sup_{0\le t\le T,\, x\in\R} \frac{\l\| f(t, x) \r\|_k}{\psi(t, x)}.
\end{align}

Before we proceed to the Picard iteration scheme that shows the existence of $\ur$, we prove a key result that will be used frequently. This next result is also included to give us a sense of our methods in a simpler setting; indeed, it will be modified in a forthcoming section.


\begin{prop}\label{prop:psi_int}
Fix $T>0, \, x\in \R$, and let $\psi$ be as defined above. Let $\beta>0$ and suppose that $\wA\ge1$ and
\be \label{eq:CB}
        \wC\wB > 2\beta \wA^2 e^{\wB T}.
    \ee
For $\alpha>-1,\, 0\le \gamma \le 1$ we have for all $t\le T$
\begin{align*}
    \int_0^t (t-s)^\alpha \int_{\R} p_{\beta(t-s)}(y-x) |y-x|^{\gamma}  \frac{\psi(s, y)}{\psi(t, x)}\, dyds \lesssim_{\alpha, \beta} \left[(\wA |x| + \wC) \wB- 2\beta\wA^2 e^{\wB T}\right]^{-\alpha-1}.
\end{align*}
\end{prop}
\begin{proof}
First, the definition of $\psi(t, x)$ and the triangle inequality yields
\begin{align}\label{eq:frac:psi}
\begin{split}
    \frac{\psi(s, y)}{\psi(t, x)} &= \exp\l((\wA |y| + \wC) e^{\wB s}-(\wA |x| + \wC) e^{\wB t}\r)\\
    &\le \exp\l(-(\wA |x| + \wC) (e^{\wB t}-e^{\wB s}) +\wA |y-x| e^{\wB s}\r)\\
    &\le  \exp\l(-(\wA |x| + \wC) e^{\wB s}\wB(t-s)\r) \exp\l(\wA |y-x| e^{\wB s}\r).
\end{split}
\end{align}
We applied the Mean Value Theorem for $e^{\wB s}$ in the last step. 

It is easy to see that for all $a\ge1$ and $z\ge0$ maximizing the function $z^\theta e^{-az}$ on $[0, \infty)$ for $0\le \theta\le a$ leads to
\begin{align}\label{eq:eta:1/4}
    z^\theta e^{az} \le \l(\frac{\theta}{ae}\r)^\theta e^{2az} \le e^{2az}.
\end{align}

This inequality for $\wA\ge1$ and Lemma \ref{lem:momgen} gives
\begin{align*}
    &\int_{\R} p_{\beta(t-s)}(y-x) |y-x|^{\gamma}  \frac{\psi(s, y)}{\psi(t, x)}\, dy \\
    &\le \exp\l(-(\wA |x| + \wC) e^{\wB s}\wB(t-s)\r) \int_{\R} p_{\beta(t-s)}(y-x) |y-x|^{\gamma}\exp\l(\wA |y-x| e^{\wB s}\r) \, dy \\
    &\le \exp\l(-(\wA |x| + \wC) e^{\wB s}\wB(t-s)\r) \int_{\R} p_{\beta(t-s)}(y-x) \exp\l(2\wA |y-x| e^{\wB s}\r) \, dy \\
    &\lesssim_{\gamma} \exp\l[-(t-s)e^{\wB s}\l\{(\wA |x| + \wC) \wB- 2\beta\wA^2 e^{\wB s}\r\}\r] 
\end{align*}
Therefore from the assumption \eqref{eq:CB} it follows that
\begin{align*}
    &\int_0^t (t-s)^\alpha \int_{\R} p_{\beta(t-s)}(y-x) |y-x|^{\gamma}  \frac{\psi(s, y)}{\psi(t, x)}\, dyds \\
    &\lesssim_{\beta, \gamma}  \int_0^t  \exp\l[-(t-s)e^{\wB s}\l\{(\wA |x| + \wC) \wB- 2\beta\wA^2 e^{\wB s} \r\}\r] (t-s)^{\alpha} \, ds \\
    &\lesssim_{\alpha, \beta} \left[(\wA |x| + \wC) \wB- 2\beta\wA^2 e^{\wB T}\right]^{-\alpha-1}.
\end{align*}
The last bound follows by the integral bound 
\begin{align}\label{eq:gamma}
    \int_0^t s^{a} e^{-bs} ds \le b^{-(a+1)} \Gamma(a+1).
\end{align}
This proves the proposition. 
\end{proof}

We now turn to the proof of existence of the mild solutions of \eqref{eq:SHE:rho}. As usual, we will show that Picard approximations to $\ur$ converge to the solution.

\begin{prop}\label{prop:u:existence}
Let Assumptions \ref{assuptions} hold. Fix $T\ge 1,\, \rho$ as in \eqref{eq:rho} and let $k\ge2$. We can find appropriate positive constants $\wA, \, \wB $ and $ \wC$ such that there exists a unique mild solution to \eqref{eq:SHE:rho} satisfying
\[ \|u^{(\rho)}\|_{T,k} <\infty. \]
\end{prop}
\begin{proof}
Let $k\ge 2$. We construct a solution using Picard's iteration scheme. Let 
\begin{align*}
    u^{(\rho, 0)}_t(x) = \int_\R p_t(y-x) u_0(y) \,dy,
\end{align*}
and inductively set
\begin{align*}
    u^{(\rho, n)}_t(x) := \int_\R p_t(y-x) u_0(y) \,dy  &+\int_0^t\int_\R p_{t-s}(y-x)\, b\left(|u^{(\rho, n-1)}_s(y) | \wedge \rho(y)\right) dy ds \\
    &+\int_0^t\int_\R p_{t-s}(y-x) \,\sigma\l( |u^{(\rho, n-1)}_s(y) |\wedge \rho(y) \r) W(dy ds).
\end{align*}
Minkowski's inequality gives
\begin{align}\label{eq:pic:mom}
\begin{split}
    & \frac{1}{\psi(t, x)} \l\|u^{(\rho, n)}_t(x) - u^{(\rho, n-1)}_t(x)\r\|_k \\
    &\le  \frac{1}{\psi(t, x)} \l\|\int_0^t\int_\R p_{t-s}(y-x) \l[b\l(|u^{(\rho, n-1)}_s(y) |\wedge \rho(y)\r) -  b\l(|u^{(\rho, n-2)}_s(y) | \wedge \rho(y)\r)\r] dy ds \r\|_k \\
    &\qquad + \frac{1}{\psi(t, x)}\l\| \int_0^t\int_{\R} p_{t-s}(y-x) \,\l[\sigma\l(|u^{(\rho, n-1)}_s(y) |\wedge \rho(y) \r)- \sigma\l(|u^{(\rho, n-2)}_s(y) |\wedge \rho(y) \r) \r]W(dy ds) \r\|_k \\
\end{split}
\end{align}
By definition of $\rho$ and $b$ we find
\begin{align} \label{eq:drift:bd}
   \l| b\l(u \wedge \rho(y)\r) - b\l(v \wedge \rho(y)\r) \r| \le 2|u-v|\log [1 + \rho(y)]
\end{align}
as $b(\cdot \wedge \rho(y))$ is Lipschitz with Lipschitz constant at most $2\log[1+\rho(y)]$. Similarly by the regularity asumption \eqref{eq:sigma:reg} we get
\begin{align} \label{eq:sigma:bd}
   \l| \sigma\l(u \wedge \rho(y)\r) - \sigma\l(v \wedge \rho(y)\r) \r|\lesssim |u-v|\log^{\eta} [1 + \rho(y)].
\end{align}

Using Jensen's inequality, we bound the drift term as:
\begin{align}\label{eq:mom:dr}\begin{split}
    &\frac{1}{\psi(t, x)} \l\|\int_0^t\int_\R p_{t-s}(y-x) \,\l[b\l(|u^{(\rho, n-1)}_s( y)| \wedge \rho(y)\r) -  b\l(|u^{(\rho, n-2)}_s( y)| \wedge \rho(y)\r)\r]dy ds  \r\|_k \\
    &\le\frac{1}{\psi(t, x)} \int_0^t\int_{\R} p_{t-s}(y-x) \l\|b\l(|u^{(\rho, n-1)}_s( y)| \wedge \rho(y)\r) -  b\l(|u^{(\rho, n-2)}_s(y)| \wedge \rho(y)\r)\r\|_k dy ds \\
    & \lesssim \int_0^t\int_{\R} p_{t-s}(y-x) (\A|y|+\C)  \frac{\l\|u^{(\rho, n-1)}_s(y)-u^{(\rho, n-2)}_s(y) \r\|_{T, k} }{\psi(s,y)}\cdot\frac{\psi(s,y)}{\psi(t,x)}\, dyds \\
    & \lesssim \l\|u^{(\rho, n-1)}- u^{(\rho, n-2)}\r\|_{T,k} \int_0^t\int_{\R} p_{t-s}(y-x) (\A|y|+\C) \cdot \frac{\psi(s,y)}{\psi(t,x)}\, dyds \\
    & \lesssim \A  \l\|u^{(\rho, n-1)}-u^{(\rho, n-2)}\r\|_{T,k}\int_0^t\int_{\R} p_{t-s}(y-x) |y-x| \cdot \frac{\psi(s, y)}{\psi(t, x)}\, dyds\\
    & \qquad + (\A |x| + \C) \l\|u^{(\rho, n-1)}-u^{(\rho, n-2)}\r\|_{T,k}\int_0^t\int_{\R} p_{t-s}(y-x) \cdot  \frac{\psi(s, y)}{\psi(t, x)} \, dyds \\
    &\lesssim \l\|u^{(\rho, n-1)}-u^{(\rho, n-2)}\r\|_{T,k} \l[ \frac{\A}{\wC \wB- 2\wA^2 e^{\wB T}} + \frac{(\A|x| + \C)}{ (\wA |x| + \wC) \wB- 2\wA^2 e^{\wB T}} \r].
\end{split}
\end{align}
We used the regularity estimate \eqref{eq:drift:bd}, the form of $\rho$ and the triangle inequality in the second, third and fourth inequalities above. The last inequality is obtained from Proposition \ref{prop:psi_int} under the condition
\begin{align*}
    \wC\wB > 2\wA^2 e^{\wB T}.
\end{align*}

Next we bound the noise term. Clearly for $\theta\le1$
\begin{align}\label{eq:subadditivity}
    (a+b)^\theta \le a^\theta + b^\theta
\end{align}
where $a, b$ are non-negative. Thus, by Burkholder's inequality (see \cite{foon-khos-09})
\begin{align}\label{eq:mom:no}
\begin{split}
    &\frac{1}{\psi^2(t, x)} \l\| \int_0^t\int_\R p_{t-s}(y-x) \left[\sigma\l(|u^{(\rho, n-1)}_s(y)| \wedge \rho(y)\r)-\sigma\l(|u^{(\rho, n-2)}_s(y)| \wedge \rho(y)\r)\right] W(dyds) \r\|_k^2 \\
    &\quad \le 4k \int_0^t\int_\R p^2_{t-s}(y-x) \frac{\l\|u^{(\rho, n-1)}_s(y)-u^{(\rho, n-2)}_s(y)\r\|_k^2 }{\psi^2(t, x)} \log^{2\eta}[1+\rho(y)] \, dy ds\\
    &\quad \le 4k \int_0^t\int_\R p^2_{t-s}(y-x) (\A|y|+\C)^{2\eta} \frac{\l\|u^{(\rho, n-1)}_s(y)-u^{(\rho, n-2)}_s(y)\r\|_k^2 }{\psi^2(t, x)} \, dy ds\\
    &\quad \lesssim k \l\|u^{(\rho, n-1)}- u^{(\rho, n-2)}\r\|_{T,k}^2 \int_0^t (t-s)^{-1/2} \int_{\R} p_{(t-s)/2}(y-x) (\A|y|+\C)^{2\eta} \frac{\psi^2(s, y)}{\psi^2(t, x)}\, dy ds \\
    &\quad \lesssim k \A^{2\eta} \l\|u^{(\rho, n-1)}- u^{(\rho, n-2)}\r\|_{T,k}^2 \int_0^t (t-s)^{-1/2} \int_{\R} p_{(t-s)/2}(y-x) |y-x|^{2\eta} \frac{\psi^2(s, y)}{\psi^2(t, x)}\, dy ds \\
    &\qquad + k (\A|x|+\C)^{2\eta} \l\|u^{(\rho, n-1)}- u^{(\rho, n-2)}\r\|_{T,k}^2 \int_0^t (t-s)^{-1/2} \int_{\R} p_{(t-s)/2}(y-x) \frac{\psi^2(s, y)}{\psi^2(t, x)}\, dy ds \\
    &\quad \lesssim k\l\|u^{(\rho, n-1)}- u^{(\rho, n-2)}\r\|_{T,k}^2 \l[ \frac{\A^{2\eta}}{\left[\wC \wB- 2\wA^2 e^{\wB T} \right]^{\frac12}} + \frac{(\A|x|+\C)^{2\eta} }{\left[(\wA |x| + \wC) \wB- 2\wA^2 e^{\wB T}\right]^{\frac12}} \r] \\
    &\quad \lesssim k\l\|u^{(\rho, n-1)}- u^{(\rho, n-2)}\r\|_{T,k}^2 \l[ \sqrt{\frac{\A}{\left[\wC \wB- 2\wA^2 e^{\wB T} \right]}} + \sqrt{\frac{(\A|x|+\C)}{\left[(\wA |x| + \wC) \wB- 2\wA^2 e^{\wB T}\right]}} \r],
\end{split}
\end{align}
The second inequality is by \eqref{eq:rho}, and the third is due to the heat kernel identity
\begin{align}\label{eq:p_t:sq}
    p_t^2(x) = \frac{1}{2\sqrt{\pi t}} p_{t/2}(x).
\end{align}
Note that $\psi^2(t,x)$ is of the same form as $\psi(t,x)$, but with $\wA,\,\wC$ replaced by $2\wA, \, 2\wC$ respectively; whereas $\wB$ does not change. It is important to note here that both of the above bounds \eqref{eq:mom:dr} and \eqref{eq:mom:no} hold under the restriction
\bes 
        \wC\wB >2 \wA^2 e^{\wB T}.
    \ees
The last inequality holds so long as $\A, \C\ge1$ and $\eta\le \frac{1}{4}$.

Now we choose our parameters $\wA, \, \wB, \, \wC$ as follows 
\begin{equation} \label{choice:wt:ABC}
 \wA = \A, \qquad \wB=\mathbf K,\qquad\wC  =   \frac{\wA^2 e^{\wB T}}{\wB} \l( 2 + \mathbf K T\C\cdot k^2 \r),
\end{equation}
where $\mathbf K$ is a constant to be chosen large later. Plugging this along with \eqref{eq:mom:dr}, \eqref{eq:mom:no} into \eqref{eq:pic:mom} gives
\begin{align*}
\begin{split}
& \frac{1}{\psi(t, x)} \l\|u^{(\rho, n)}_t(x) -u^{(\rho, n-1)}_t(x) \r\|_k \\
&\lesssim \l\|u^{(\rho, n-1)}- u^{(\rho, n-2)}\r\|_{T,k}\cdot \l[ \frac{\A}{\A^2 e^{\mathbf K T}\mathbf K T\C\cdot  k^2} + \frac{(\A|x| + \C)}{ \A \mathbf{K} |x| + \A^2 e^{\mathbf{K} T}\mathbf K T\C\cdot k^2} \r. \\
& \hspace{5cm} \l. + \sqrt[4]{\frac{k^2\A}{ \A^2 e^{\mathbf{K} T} \mathbf K T\C\cdot k^2}} + \sqrt[4]{\frac{k^2(\A|x|+\C)}{(\A\mathbf{K} |x| + \A^2 e^{\mathbf{K} T} \mathbf K T\C\cdot k^2}}\;\;  \r],
\end{split}
\end{align*}
where we used \eqref{eq:subadditivity} for the last two terms. It is clear that with a large choice of $\mathbf K$ the coefficient of $\l\|u^{(\rho, n-1)}-u^{(\rho, n-2)} \r\|_{T,k}$ on the right hand side is less than $\frac12$ {\it uniformly} over $x$. Taking supremum over $t\le T, \, x\in \R$ on the left hand side we obtain
\[ \l\|u^{(\rho, n)}- u^{(\rho, n-1)}\r\|_{T,k} \le  \frac12 \l\|u^{(\rho, n-1)}- u^{(\rho, n-2)}\r\|_{T,k}\]
for $n\ge2$. 

Next, since $u_0\in C_{\text{tem}}(\R)$ we put $\lambda=\wA e^{\wB T}$ in \eqref{eq:tem:semino} and obtain
\begin{align*}
    u_0(y) \le \big\|u_0\big\|^{\text{tem}}_{\wA e^{\wB T}} \; e^{\wA e^{\wB T}|y|}.
\end{align*}
As a result
\begin{align*}
    \frac{1}{\psi(t, x)} \int_\R p_t(y-x) u_0(y) \,dy \,&\lesssim \big\|u_0\big\|^{\text{tem}}_{\wA} \; \exp\Big[ -\l(\wA |x| + \wC \r)\Big] \int_\R p_t(y-x) e^{\wA |y|} \,dy \, \\
    &\lesssim \big\|u_0\big\|^{\text{tem}}_{\wA} \; \exp\l( -\wC \r) \int_\R p_t(y-x) e^{\wA |y-x|} \,dy \, \\
    &\lesssim \big\|u_0\big\|^{\text{tem}}_{\wA} \; \exp\l( \frac{\wA^2T}{2} - \wC \r) \,\\
    &<\, \infty
\end{align*}
for each time $t\le T$. Using this we can show that the weighted moments satisfy $\|u^{\rho, n}\|_{T, k} < \infty$ uniformly in $n$, which we skip. A standard Picard iteration scheme argument (see \cite{spde-utah, foon-khos-09}) shows the existence and uniqueness of a mild solution to \eqref{eq:SHE:rho}.
\end{proof}

\begin{remark}
    Note that in the proof above, for the Picard iterates we replaced the drift $b(u)$ and the noise $\sigma(u)$ by $b(|u|)$ and $\sigma(|u|)$. Let us denote the solution to this equation obtained using the Picard iteration by $u$. By a variation of Mueller's comparison principle (\cite{muel}) we obtain $u\ge0$ because $b(0)=\sigma(0)=0$ (to be precise, use \cite{mytn-neum} for spatially dependent noise, then sequentially truncate spatial dependence in the drift and apply the comparison theorem of \cite{geis-mant}). We thus conclude that the solution $u$ with $b(|u|),\sigma(|u|)$ in fact also solves the equation with $b(u), \sigma(u)$. We will use the same argument in the next section as well without mention.
\end{remark}

\section{The random field $\wrh$}
Let $L\ge 1$ be fixed. Denote by $\pl_t(x, y)$ the periodic heat kernel on $[-L, L]$. It is connected to the Gaussian density $p$ via the identity
\begin{align}\label{eq:pL}
   \pl_t(x, y) = \sum_{k\in\Z} p_t(y-x+2kL).
\end{align}

Define the random field $\wrh_t(x),\,t\le T,\, x\in \l[-L, L\r]$ as the mild solution to
\begin{align}\label{eq:w_t}
\begin{split}
    \wrh_t(x) = \int_{-L}^{L} \pl_t(x, y) u_0(y) \,dy\, &+\int_0^t\int_{-L/2}^{L/2} \pl_{t-s}(x, y) \, b\l(\wrh_s(y) \wedge \rho(y)\r) dyds \\
    &+ \int_0^t\int_{-L/2}^{L/2} \pl_{t-s}(x, y) \, \sigma\l(\wrh_s(y) \wedge \rho(y)\r) W(dyds),
\end{split}
\end{align}
The reader will have noticed the similarity of $\wrh$ to the stochastic heat equation on $[-L, L]$ with periodic boundary conditions; however, we have restricted the spatial integrals to a smaller region that is convenient for our purposes. It should be noted that $\wrh$ is still a function-valued Markov process on $[-L, L]$. Our first task is to show that $\wrh$ exists and find its moments in the next proposition.

For $\psi$ as in \eqref{eq:psi}, define a norm for functions $f(t,x),\, x\in [-L, L],\, t\le T$ by
\[ \| f\|_{T, k, L}:= \sup_{t\le T,\; x\in\l[-L, L\r]}  \frac{\l\|f(t, x) \r\|_k}{\psi(t, x)}. \]
The above norm is dependent on $\wA, \wB, \wC$ as well, but we have dropped it from the notation for brevity.

\begin{prop}\label{prop:w:existence}
Let Assumptions \ref{assuptions} hold. Fix $T\ge 1$ and $\A$ in \eqref{eq:rho} and let $k\ge2$. We can find appropriate positive constants $\wA, \, \wB $ and $ \wC$ depending on $\rho, k$ and $T$ such that there exists a unique mild solution to \eqref{eq:w_t} satisfying
\[ \|\wrh\|_{T,k, L} <\infty, \]
for any $\C\le L$ and $L$ sufficiently large depending only on $\A, k$ and $T$.
\end{prop}
\begin{proof}
Let $k\ge 2$. Similar to the proof of Proposition \ref{prop:u:existence}, we set up Picard's iteration scheme. Let 
\begin{align*}
    w^{(\rho, L, 0)}_t(x) = \int_{|y|\le L} \pl_t(x, y) u_0(y) \,dy,
\end{align*}
and inductively define
\begin{align*}
    w^{(\rho, L, n)}_t(x) := \int_{|y|\le L} \pl_t(x, y) u_0(y) \,dy  &+\int_0^t\int_{|y|\le L/2} \pl_{t-s}(x, y)\, b\left(|w^{(\rho, L, n-1)}_s(y)| \wedge \rho(y)\right) dy ds \\
    &+\int_0^t\int_{|y|\le L/2} \pl_{t-s}(x, y) \,\sigma\l(|w^{(\rho, L, n-1)}_s(y)| \wedge \rho(y) \r) W(dy ds).
\end{align*}
 Minkowski's inequality gives
\begin{align}\label{eq:pic:mom:w}
\begin{split}
    & \frac{1}{\psi(t, x)} \l\|w^{(\rho, L, n)}_t(x) - w^{(\rho, L, n-1)}_t(x)\r\|_k \\
    &\le  \frac{1}{\psi(t, x)} \l\|\int_0^t\int_{|y|\le L/2} \pl_{t-s}(x, y) \l[b\l(|w^{(\rho, L, n-1)}_s(y)| \wedge \rho(y)\r) -  b\l(w^{|(\rho, L, n-2)}_s(y)| \wedge \rho(y)\r)\r] dy ds \r\|_k \\
    &\qquad + \frac{1}{\psi(t, x)}\l\| \int_0^t\int_{|y|\le L/2} \pl_{t-s}(x, y) \,\l[\sigma\l(|w^{(\rho, L, n-1)}_s(y)| \wedge \rho(y) \r)- \sigma\l(|w^{(\rho, L, n-2)}_s(y)| \wedge \rho(y) \r) \r]W(dy ds) \r\|_k \\
\end{split}
\end{align}
A simple calculation for $y\in[-L/2, L/2]$ and $ x\in [-L, L]$ reveals that
\begin{align}\label{eq:pl:bound}
\begin{split}
    \sum_{k\neq0} p_t(x, y+2kL) &\lesssim \frac{1}{\sqrt{t}} \sum_{k\neq0} \exp\l(-\frac{(y-x+2kL)^2}{2t}\r) \\
    &\lesssim_T \frac{1}{\sqrt{t}} \exp\l(-\frac{L^2}{8t}\r).
\end{split}
\end{align}
The drift term leads to
\begin{align}\label{eq:mom:dr:w}\begin{split}
    &\frac{1}{\psi(t, x)} \l\|\int_0^t\int_{|y|\le L/2} \pl_{t-s}(x, y) \,\l[b\l(|w^{(\rho, L, n-1)}_s( y)| \wedge \rho(y)\r) -  b\l(|w^{(\rho, L, n-2)}_s( y)| \wedge \rho(y)\r)\r]dy ds  \r\|_k \\
    &\le\frac{1}{\psi(t, x)} \int_0^t\int_{\R} p_{t-s}(y-x) \l\|b\l(|w^{(\rho, L, n-1)}_s( y)| \wedge \rho(y)\r) -  b\l(|w^{(\rho, L,n-2)}_s(y)| \wedge \rho(y)\r)\r\|_k dy ds \\
    &\qquad+\frac{1}{\psi(t, x)} \int_0^t\int_{|y|\le L/2} \sum_{k\neq0} p_{t-s}(y-x+2kL) \l\|b\l(|w^{(\rho, L, n-1)}_s( y)| \wedge \rho(y)\r) -  b\l(|w^{(\rho, L, n-2)}_s(y)| \wedge \rho(y)\r)\r\|_k dy ds \\
    &\lesssim_T \l\|w^{(\rho, L, n-1)}- w^{(\rho, L, n-2)}\r\|_{T,k, L} \l[ \int_0^t\int_{\R} p_{t-s}(y-x) (\A|y|+\C) \cdot \frac{\psi(s,y)}{\psi(t,x)}\, dyds \r.\\
    &\hspace{3cm}+ \l. \l(\frac {\A L}{2}+\C\r) \exp\l[\l( \frac {\wA L}{2} + \wC\r)e^{\wB T}\r] \int_0^t \frac{L}{\sqrt{t-s}} \exp\l(-\frac{L^2}{8(t-s)}\r) \, ds \r].
\end{split}
\end{align}
We used the form of $\pl$ from \eqref{eq:pL} in the first inequality and estimate \eqref{eq:drift:bd} in the second inequality.

Next we bound the noise term. From \eqref{eq:pl:bound} and the inequality $(a+b)^2 \le 2a^2+2b^2$ it follows that
\begin{align*}
    \l[\pl_{t}(x,y)\r]^2 \lesssim_T \frac{1}{\sqrt{t}} p_{t/2}(y-x) + \frac{1}{t} \exp\l(-\frac{L^2}{4t}\r).
\end{align*}
This estimate, Burkholder's inequality, and \eqref{eq:sigma:bd} show that
\begin{align}\label{eq:mom:no:w}
\begin{split}
    &\frac{1}{\psi^2(t, x)} \l\| \int_0^t\int_{|y|\le L/2} \pl_{t-s}(x,y) \left[\sigma\l(|w^{(\rho, L, n-1)}_s(y)| \wedge \rho(y) \r)-\sigma\l(|w^{(\rho, L, n-2)}_s(y)| \wedge \rho(y) \r)\right] W(dyds) \r\|_k^2 \\
    &\quad \lesssim 4k \int_0^t\int_{|y|\le L/2} \l[\pl_{t-s}(x,y)\r]^2 \frac{\l\|w^{(\rho, L, n-1)}_s(y)- w^{(\rho, L, n-2)}_s(y)\r\|_k^2 }{\psi^2(t, x)} \log^{2\eta}[1+\rho] \, dy ds\\
    &\quad \lesssim 4k \l\|w^{(\rho, L, n-1)}- w^{(\rho, L, n-2)}\r\|_{T,k,L}^2 \l[ \int_0^t (t-s) ^{-1/2} \int_\R p_{(t-s)/2}(y-x) (\A|y|+\C)^{2\eta} \frac{\psi^2(s, y)}{\psi^2(t, x)} \, dy ds \r.\\
    &\qquad\qquad + \l. \l(\frac{\A L}{2}+\C\r)^{2\eta} \exp\l[2\l( \frac {\wA L}{2} + \wC\r)e^{\wB T}\r] \int_0^t \frac{L}{(t-s)} \exp\l(-\frac{L^2}{4(t-s)}\r) \, ds \r].
\end{split}
\end{align}

We choose our parameters $\wA, \, \wB, \, \wC$ as in \eqref{choice:wt:ABC}. Recalling the assumptions on $\A, \C$ and using Lemma \ref{lem:pl:rem:int} we take $L$ large enough depending on $\A, T, k$ to ensure that the coefficient of
\begin{align*}
\begin{split}
\l\|w^{(\rho, L, n-1)}_t(x) -w^{(\rho, L, n-2)}_t(x) \r\|_{T,k,L} 
\end{split}
\end{align*}
is at most $\frac12$ uniformly over $x\in[-L, L]$. Taking supremum over $t\le T, \, x\in [-L, L]$ on the left hand side we obtain
\[ \l\|w^{(\rho, L, n)}- w^{(\rho, L, n-1)}\r\|_{T,k, L} \le  \frac12 \l\|w^{(\rho, L, n-1)}- w^{(\rho, L, n-2)}\r\|_{T,k, L}.\]
We can also show that the weighted moments satisfy $\|w^{\rho, L, n}\|_{T, k, L} < \infty$ uniformly in $n$ (see proof of Proposition \ref{prop:u:existence}). The proof can now be completed in the usual way.
\end{proof}

\begin{remark}
    The reason for working with integrals over $[-L/2, L/2]$ in the definition of $\wrh$ is clear from the previous proof. Indeed, it is essential for the deduction \eqref{eq:pl:bound}.
\end{remark}

\section{Difference between $\ur$ and $\wrh$}
As $\pl$ converges to $p$ when the domain size increases without bound, one expects that the random fields $\ur$ and $\wrh$ should be close when considered away from the boundary of $[-L, L]$ for large $L$. This section proves this intuition.

Let $\lambda>0$ and introduce the function $\phi:\R\to\R_+$ given by
\begin{align}\label{eq:phi}
    \phi(x) := \exp\l[ \lambda \l(\frac{L}{2} -|x|\r)^2\r].
\end{align}
The next proposition is an analogue of Proposition \ref{prop:psi_int}. It will be used in the succeeding proposition.

\begin{prop}\label{prop:phi:psi2}
Fix $T\ge1$ and $L\ge1$. Let $x\in [-L/4,\, L/4]$, and let $\psi$ be as defined as in \eqref{eq:psi}. Let $\beta>0$ and suppose that $\wA\ge1$ and
\be \label{eq:CB:L}
    \wC\wB > 4\beta\l[\wA^2 e^{2\wB T}+\lambda^2 L^2\r].
\ee
For $\alpha>-1,\, 0\le \gamma \le 1$ we have for all $t\le T$
\begin{align}
    &\label{eq:phi:psi:1}\int_0^t (t-s)^\alpha \int_{|y|\le L/2} p_{\beta(t-s)}(y-x)  \frac{\phi(x)}{\phi(y)} \frac{\psi(s, y)}{\psi(t, x)}|y-x|^{\gamma} \, dyds \\
    &\nonumber\hspace{3cm} \lesssim_{\alpha, \beta} \l\{(\wA |x| + \wC) \wB-4\beta\l(\wA^2 e^{2\wB T}+\lambda^2 L^2\r)\r\}^{-\alpha-1}
\end{align}
In addition if $\lambda<\frac{1}{4\beta T}$ we have for all $t\le T$
\begin{align}&\label{eq:phi:psi:2}
    \int_0^t (t-s)^\alpha \int_{|y|> L/2} p_{\beta(t-s)}(y-x)  \phi(x) \frac{\psi(s, y)}{\psi(t, x)}|y-x|^{\gamma} \, dyds \\
    &\nonumber\hspace{3cm}\lesssim_{\alpha,\beta} \left[(\wA |x| + \wC) \wB- 4\beta\wA^2 e^{\wB T}\right]^{-\alpha-1}.
\end{align}
\end{prop}

\begin{proof}
We first note that for $x$ and $y$ in $[-L/2, L/2]$
\begin{align}\label{eq:frac:phi}
    \frac{\phi(x)}{\phi(y)} &= \exp\l[ \lambda \l(\frac{L}{2} -|x|\r)^2 - \lambda \l(\frac{L}{2} -|y|\r)^2\r] \le \exp\Big[ \lambda L |y-x|\Big],
\end{align}
thanks to the identity $a^2-b^2=(a-b)(a+b)$ and triangle inequality. Using this bound along with \eqref{eq:frac:psi} and \eqref{eq:eta:1/4} we obtain
\begin{align*}
&\int_{|y|\le L/2} p_{\beta(t-s)}(y-x) \frac{\phi(x)}{\phi(y)} \frac{\psi(s, y)}{\psi(t, x)}|y-x|^{\gamma} dy\\
&\le \int_{\R} p_{\beta(t-s)}(y-x) \exp\l(-(\wA |x| + \wC) e^{\wB s}\wB(t-s)\r) \exp\l(2|y-x| \l\{\wA e^{\wB T}+\lambda L\r\}\r) dy\\
&\lesssim \exp\left(4\beta(t-s)\l\{\wA^2 e^{2\wB T}+\lambda^2 L^2\r\}\right) \exp\l(-(\wA |x| + \wC) \wB(t-s)\r),
\end{align*}
using Lemma \ref{lem:momgen} in the second inequality. Therefore
\begin{align*}
&\int_0^t (t-s)^{\alpha}\int_{|y|\le L/2} p_{\beta(t-s)}(y-x) \frac{\phi(x)}{\phi(y)} \frac{\psi(s, y)}{\psi(t, x)}|y-x|^{\gamma} \, dyds\\
&\lesssim \int_0^\infty s^{\alpha}\exp\left(-\l[\wB\l(\wA |x| + \wC\r)-4\beta\l\{\wA^2 e^{2\wB T}+\lambda^2 L^2\r\}\r]s\r)\, ds\\
&\lesssim_{\alpha, \beta} \l\{(\wA |x| + \wC) \wB-4\beta\l(\wA^2 e^{2\wB T}+\lambda^2 L^2\r)\r\}^{-\alpha-1}.
\end{align*}
The last inequality uses the bound \eqref{eq:gamma} and $\wC\wB >4\beta\l[\wA^2 e^{2\wB T}+\lambda^2 L^2\r]$.

We next proceed to \eqref{eq:phi:psi:2}. We will exploit the following property of the weight $\phi$: whenever $x\in[-L/2, L/2]$ and $y\notin[-L/2, L/2]$, then the inequality $\frac{L}{2}-|x| \le |x-y|$ shows
\begin{align*}
    \exp\l( -\frac{(y-x)^2}{4\beta t}\r) \phi(x) \le 1,
\end{align*}
when $\lambda<\frac{1}{4\beta t}$. This leads to the following useful bound when $x\in [-L/2, L/2]$ and $y\notin [-L/2, L/2]$:
\begin{align}\label{Prop:phi:out}
    p_{\beta t}(y-x) \phi(x) \le \sqrt{2}\cdot  p_{2\beta t}(y-x),
\end{align}
if $\lambda<\frac{1}{4\beta t}$. In particular, if $t\le T$ then assumption $\lambda<\frac{1}{4\beta T}$ suffices for our purposes. Therefore 
\begin{align*}
&\int_0^t (t-s)^{\alpha} \int_{|y|> L/2} p_{\beta(t-s)}(y-x) \phi(x) |y-x|^{\gamma} \frac{\psi(s, y)}{\psi(t, x)} dyds\\
&\lesssim \int_0^t (t-s)^{\alpha} \int_{\R} p_{2\beta (t-s)}(y-x) |y-x|^{\gamma} \frac{\psi(s, y)}{\psi(t, x)} dyds\\
&\lesssim_{\alpha, \beta} \left[(\wA |x| + \wC) \wB- 4\beta\wA^2 e^{\wB T}\right]^{-\alpha-1},
\end{align*}
here for the last inequality we appealed to the Proposition \ref{prop:psi_int} with $\beta$ replaced by $2\beta$.
\end{proof}

Now we prove the heuristic which was advertised at the beginning of the section. The proof involves lengthy calculations due to the aforementioned boundary phenomenon, which we address using the weight function $\phi$.

\begin{prop}\label{prop:u-w:diff}
    Let the assumptions in \ref{assuptions} hold. Fix $T\ge 1$ and $\A$ in \eqref{eq:rho}. For all $k\ge 2$ , we can find constants $\mathbf{C}_1, \mathbf{C}_2, \mathbf{C}_3$ and $\mathbf C_4$ depending only on $\A, T$ and $ k$, such that 
    \begin{align*}
        &\sup_{|x|\le \frac{L}{4},\, t\le T}\l\| \ur_t(x) - \wrh_t(x) \r\|_k \le \mathbf{C}_1 e^{\mathbf C_2 L} e^{\mathbf C_3 \C} \exp\l(-\frac{\mathbf{C_4}L^2}{\C}\r),
    \end{align*}
holds for any $\C\le L$ and $L$ large enough depending only on $\A, T$ and $k$.
\end{prop}
\begin{proof}
    Fix $L\ge1$, to be taken large eventually. Let $|x| \le L/2$ be fixed. We will choose $\lambda$ small appropriately. We have by Minkowski's inequality
    \begin{align}\label{eq:u-w}
    \begin{split}
    &\l\|\wrh_t(x) - \ur_t(x) \r\|_k\\
    &\le \l|\int_\R p_t(y-x)u_0(y) \, dy - \int_{-L}^L \pl_t(x, y) u_0(y)\, dy \r|_k \\
    &\quad + \l\| \int_0^t\int_{-L/2}^{L/2} \pl_{t-s}(y-x) b\l(\wrh_s(y) \wedge \rho(y)\r) dyds - \int_0^t\int_\R p_{t-s}(y-x) b\l(\ur_s(y) \wedge \rho(y)\r) dyds \r\|_k \\
    &\quad + \l\|\int_0^t\int_{-L/2}^{L/2} \pl_{t-s}(y-x) \sigma\l(\wrh_s(y) \wedge \rho(y)\r) W(dyds) - \int_0^t\int_\R p_{t-s}(y-x) \sigma\l(\ur_s(y) \wedge \rho(y)\r) W(dyds)\r\|_k \\
    &=\, (I) + (II) + (III).
    \end{split}
\end{align}
It is easy to see that
\begin{align}\label{eq:u-w:I}
\begin{split}
    (II) &\le \l\| \int_0^t\int_{-L/2}^{L/2} p_{t-s}(y-x) \Big[ b\l(\wrh_s(y) \wedge \rho( y)\r) - b\l(\ur_s(y) \wedge \rho(y)\r) \Big] dyds \r\|_k \\
    &\hspace{2cm} + \l\| \int_0^t\int_{-L/2}^{L/2} \l[ \pl_{t-s}(x, y) - p_{t-s}(y-x) \r] b\l(\wrh_s(y) \wedge
    \rho( y)\r) dyds \r\|_k\\
    &\hspace{2cm} + \l\| \int_0^t\int_{|y|>L/2} p_{t-s}(y-x) b\l(\ur_s(y) \wedge \rho(y)\r) dyds \r\|_k,
\end{split}
\end{align}
and,
\begin{align}\label{eq:u-w:II}
\begin{split}
    (III) &\le \l\|\int_0^t\int_{-L/2}^{L/2} p_{t-s}(y-x) \Big[ \sigma\l(\wrh_s(y) \wedge \rho(y)\r) - \sigma\l(\ur_s(y) \wedge \rho(y)\r) \Big] W(dyds)\r\|_k \\
    &\hspace{2cm} + \l\|\int_0^t\int_{-L/2}^{L/2} \l[ \pl_{t-s}(x, y) - p_{t-s}(y-x) \r] \sigma\l(\wrh_s(y) \wedge \rho(y)\r) W(dyds)\r\|_k \\
    &\hspace{2cm} + \l\| \int_0^t\int_{|y|>L/2} p_{t-s}(y-x) \sigma\l(\ur_s(y) \wedge \rho(y)\r) W(dyds)\r\|_k.
\end{split}
\end{align}
Recall the function $\psi$ defined in \eqref{eq:psi}. Consider the following norm for functions $f(t,x),\, x\in [-L/2, L/2],\, t\le T$.
\[ \| f\|_{T, k, \lambda, L}:= \sup_{t\le T,\; x\in\l[-\frac L 2, \frac L 2\r]}  \frac{\l\|f(t, x) \r\|_k\phi(x)}{\psi(t, x)}. \]
The above norm is dependent on $\wA, \wB, \wC$ as well, but we have dropped it from the notation for brevity. From \eqref{eq:u-w}, \eqref{eq:u-w:I} and \eqref{eq:u-w:II} we obtain using \eqref{eq:drift:bd}, \eqref{eq:sigma:bd} and Burkholder's inequality
\begin{align}\label{eq:diff:u-w}
\begin{split}
    \l\|\wrh_t(x) - \ur_t(x) \r\|_k \frac{\phi(x)}{\psi(t, x)} 
    &\lesssim S_0 + 2\|\ur-\wrh\|_{T, k, \lambda, L}\cdot  S_1 + S_2 +S_3 \\
    &\quad + \sqrt{16k \l\|\ur-\wrh\r\|^2_{T, k, \lambda, L}\cdot  S_4} + \sqrt{4k S_5} + \sqrt{4k S_6},
\end{split}
\end{align}
where $S_i$ are the following integrals
\begin{align*}
    S_0 &:= \frac{(I)\cdot\phi(x)}{\psi(t, x)} \\
    S_1 &:= \int_0^t\int_{|y|\le L/2} p_{t-s}(y-x) \frac{\phi(x)}{\phi(y)} \frac{\psi(s, y)}{\psi(t, x)}\log [1+ \rho( y)]\, dyds \\
    S_2 &:= \int_0^t\int_{|y|\le L/2} \l[ \pl_{t-s}(x, y) - p_{t-s}(y-x) \r] \phi(x) \frac{\psi(s, y)}{\psi(t, x)}\log [1+ \rho(y)] \frac{\l\|\wrh_s(y) \r\|_k}{\psi(s, y)} \,dyds \\
    S_3 &:= \int_0^t\int_{|y|>L/2} p_{t-s}(y-x) \phi(x) \frac{\psi(s, y)}{\psi(t, x)} \log [1+ \rho( y)] \frac{\l\|\ur_s(y) \r\|_k }{\psi(s, y)}\, dyds \\
    S_4 &:= \int_0^t \int_{|y|\le L/2} \l[p_{t-s}(y-x)\r]^2 \frac{\phi^2(x)}{\phi^2(y)} \frac{\psi^2(s, y)}{\psi^2(t, x)} \log^{2\eta} [1+ \rho( y)]\, dyds \\
    S_5 &:= \int_0^t \int_{|y|\le L/2}\l[ \pl_{t-s}(x, y) - p_{t-s}(y-x) \r]^2 \phi^2(x) \frac{\psi^2(s, y)}{\psi^2(t, x)} \log^{2\eta} [1+ \rho( y)] \frac{\l\|\wrh_s(y) \r\|_k^2}{\psi^2(s, y)}\, dyds \\
    S_6 &:= \int_0^t \int_{|y|>L/2} \Big[p_{t-s}(y-x)\Big]^2 \phi^2(x) \frac{\psi^2(s, y)}{\psi^2(t, x)} \log^{2\eta} [1+ \rho( y)] \frac{\l\|\ur_s(y) \r\|_k^2 }{\psi^2(s, y)}\, dyds.
\end{align*}
We will first bound these integrals uniformly in $L$ by carefully choosing the constants appearing in $\phi$ and $\psi$.

Clearly $\phi(x) \le \exp\l[ \lambda \l(L -|x|\r)^2\r]$
for all $x\in[-L/2,L/2]$ (see \eqref{eq:phi}). If we further assume $|x|\le L/2$ and $|y|> L/2$ then it was shown in \eqref{Prop:phi:out} that $p_t(y-x)\phi(x) \le \sqrt{2} p_{2t}(y-x)$ as long as $\lambda<1/4T$. This property helps us deduce that
\begin{align*}
    S_0 &=\l|\int_\R p_t(y-x)u_0(y) \, dy - \int_{-L}^L \pl_t(x, y) u_0(y)\, dy \r| \\
    &\le \int_{|y|> L} p_t(y-x)\phi(x)u_0(y) \, dy + \sum_{k\neq0} \int_{-L}^L p_t(y-x+2kL) \phi(x) u_0(y)\, dy \\
    &\lesssim \int_{|y|> L} p_{2t}(y-x)u_0(y) \, dy + \sum_{k\neq0} \int_{-L}^L p_{2t}(y-x+2kL) u_0(y)\, dy \\
    &\lesssim \int_{|y|> L} p_{2t}(y-x) e^{|y|} \, dy + e^{L} \int_{|y|> L} p_{2t}(y-x) \, dy \\
    &\lesssim e^{L} \int_{|y|> L} p_{2t}(y-x) e^{|y-x|} \, dy \\
    &\le e^{L} \sqrt{\int_{\R} p_{2t}(y) e^{2|y|} \, dy} \cdot \sqrt{\int_{|y|> L/2} p_{2t}(y)\, dy} \\
    &\lesssim \frac{T^\frac{1}{4}e^{2T}}{\sqrt{L}} e^{L} e^{-L^2/32T},
\end{align*}
as long as we choose
\begin{align}\label{eq:lamb:1}
    \lambda < \frac{1}{4T}.
\end{align}
In the preceding we applied the Cauchy-Schwarz inequality, the Gaussian tail bound 
\begin{align*}
    \int_a^\infty p_t(y) dy \lesssim \frac{\sqrt{t}}{a} e^{-a^2/2t}
\end{align*}
and Lemma \ref{lem:momgen} in the last two lines. On the fifth line, we made the substitution $y-x\mapsto y$ in the second integral and then used the fact that $|x|\le L/2$ and $|y|> L$ together necessitate that $|y+x|\ge L/2$. For large enough $L$ depending on $T$, we can make the above at most 1.

The remaining integrals $S_1$ through $S_6$ will be simplified in the same spirit of Proposition \ref{prop:u:existence} utilizing Proposition \ref{prop:phi:psi2} in place of \ref{prop:psi_int}.

Let us start with $S_1$. We find using \eqref{eq:phi:psi:1} from Proposition \ref{prop:phi:psi2} that
\begin{align*}
\begin{split}
S_1 &=\int_0^t \int_{|y|\le L/2} p_{t-s}(y-x) \frac{\phi(x)}{\phi(y)} \frac{\psi(s, y)}{\psi(t, x)} \l[\A|y|+\C\r] dyds \\
&\le \A \int_0^t \int_{|y|\le L/2} p_{t-s}(y-x) \frac{\phi(x)}{\phi(y)} \frac{\psi(s, y)}{\psi(t, x)}|y-x| dyds \\
&\hspace{2cm}+\l[\A|x|+\C\r] \int_0^t \int_{|y|\le L/2} p_{t-s}(y-x) \frac{\phi(x)}{\phi(y)} \frac{\psi(s, y)}{\psi(t, x)}dyds\\
&\lesssim \frac{\A}{\wC \wB-4\l(\wA^2 e^{2\wB T}+\lambda^2 L^2\r)} +\frac{\A|x|+\C}{(\wA |x| + \wC) \wB-4\l(\wA^2 e^{2\wB T}+\lambda^2 L^2\r)},
\end{split}
\end{align*}
as long as $\wC \wB >4\l(\wA^2 e^{2\wB T}+\lambda^2 L^2\r)$.

Let us move on to $S_2$. From property \eqref{Prop:phi:out} and \eqref{eq:pl:bound} we get
\begin{align*}
    S_2 &= \int_0^t\int_{|y|\le L/2} \l[ \pl_{t-s}(x, y) - p_{t-s}(y-x) \r] \phi(x) \frac{\psi(s, y)}{\psi(t, x)} [\A|y|+\C] \frac{\l\|\wrh_s(y) \r\|_k}{\psi(s, y)} \,dyds \\
    &\lesssim \l[\sup_{|y|\le L/2,\, s\le T}\frac{\l\|\wrh_s(y) \r\|_k }{\psi(s, y)}\r] \l(\frac {\A L}{2}+\C\r) \exp\l[\l( \frac {\wA L}{2} + \wC\r)e^{\wB T}\r] \\
    &\hspace{6cm} \times \int_0^t\int_{|y|\le L/2} \sum_{k\neq0} p_{2(t-s)}(x, y+2kL)\,dyds \\
    &\lesssim \l[\sup_{|y|\le L/2,\, s\le T}\frac{\l\|\wrh_s(y) \r\|_k }{\psi(s, y)}\r] \l(\frac {\A L}{2}+\C\r) \exp\l[\l( \frac {\wA L}{2} + \wC\r)e^{\wB T}\r] \\
    &\hspace{6cm} \times L \int_0^t \frac{1}{\sqrt{s}} \exp\l(-\frac{L^2}{8s}\r) \,ds
\end{align*}
As long as we choose $\lambda$ as in \eqref{eq:lamb:1}. The integral in the above line is evidently of order $e^{-L^2/4T}$ by Lemma \ref{lem:pl:rem:int}, up to a constant depending on $T$. 

With this choice \eqref{eq:lamb:1} of $\lambda$, equation \eqref{eq:phi:psi:2} and Proposition \ref{prop:phi:psi2} we obtain
\begin{align*}
S_3 &= \int_0^t\int_{|y|>L/2} p_{t-s}(y-x) \phi(x) \frac{\psi(s, y)}{\psi(t, x)} \l[\A|y|+\C\r] \frac{\l\|\ur_s(y) \r\|_k }{\psi(s, y)} dyds \\
&\lesssim \l[\sup_{y\in \R,\, s\le T}\frac{\l\|\ur_s(y) \r\|_k }{\psi(s, y)}\r] \l[\A\int_0^t\int_{|y|>L/2} p_{t-s}(y-x) \phi(x) \frac{\psi(s, y)}{\psi(t, x)}|y-x| \, dy ds \r. \\
&\l.\hspace{5cm}  + \l[\A|x|+\C\r] \int_0^t\int_{|y|>L/2} p_{t-s}(y-x) \phi(x) \frac{\psi(s, y)}{\psi(t, x)}  \, dy ds \r] \\
&\lesssim \l[\sup_{y\in \R,\, s\le T}\frac{\l\|\ur_s(y) \r\|_k }{\psi(s, y)}\r] \l[\frac{\A}{\wC \wB- 4\wA^2 e^{\wB T}} + \frac{\A|x|+\C}{(\wA |x| + \wC) \wB- 4\wA^2 e^{\wB T}}\r],
\end{align*}
as long as $\wC\wB > 4\wA^2 e^{\wB T}$. 

We next turn our attention to $S_4$. Applying \eqref{eq:phi:psi:1} from Proposition \ref{prop:phi:psi2} with $\lambda$ replaced by $2\lambda$, and $\wA, \wC$ replaced by $2\wA, 2\wC$ respectively, we obtain 
\begin{align*}
S_4 &\lesssim \int_0^t  (t-s)^{-1/2}\int_{|y|\le L/2} p_{(t-s)/2}(y-x) \frac{\phi^2(x)}{\phi^2(y)} \frac{\psi^2(s, y)}{\psi^2(t, x)} \l[\A|y|+\C\r]^{2\eta} dyds \\
&\le \A^{2\eta} \int_0^t (t-s)^{-1/2}\int_{|y|\le L/2} p_{(t-s)/2}(y-x) \frac{\phi^2(x)}{\phi^2(y)} \frac{\psi^2(s, y)}{\psi^2(t, x)} |y-x|^{2\eta} dyds \\
&\hspace{2cm} + \l[\A|x|+\C\r]^{2\eta} \int_0^t (t-s)^{-1/2}\int_{|y|\le L/2} p_{(t-s)/2}(y-x) \frac{\phi^2(x)}{\phi^2(y)} \frac{\psi^2(s, y)}{\psi^2(t, x)} dyds \\
&\lesssim \sqrt{\frac{\A}{\wC \wB-2\l(\wA^2 e^{2\wB T}+\lambda^2 L^2\r)}} + \sqrt{\frac{\A|x|+\C}{(\wA |x| + \wC) \wB-2\l(\wA^2 e^{2\wB T}+\lambda^2 L^2\r)}},
\end{align*}
since $\eta\le 1/4$. We also impose that $\wC \wB > 4\l(\wA^2 e^{2\wB T}+\lambda^2 L^2\r)$ holds.

Let us look at $S_5$ now. Observe that
\begin{align*}
    S_5 &= \int_0^t \int_{|y|\le L/2}\l[ \pl_{t-s}(x, y) - p_{t-s}(y-x) \r]^2 \phi^2(x) \frac{\psi^2(s, y)}{\psi^2(t, x)} [\A|y|+ \C]^{2\eta} \frac{\l\|\wrh_s(y) \r\|_k^2}{\psi^2(s, y)}\, dyds \\
    &\lesssim \l[\sup_{|y|\le L/2,\, s\le T}\frac{\l\|\wrh_s(y) \r\|_k^2 }{\psi^2(s, y)}\r] \l(\frac{\A L}{2} + \C\r)^{2\eta} \exp\l[2\l( \frac {\wA L}{2} + \wC\r)e^{\wB T}\r] \\
    &\hspace{6cm} \times \int_0^t \int_{|y|\le L/2} \l[\sum_{k\neq0} p_{t-s}(y-x+2kL) \phi(x) \r]^2\, dyds \\
    &\lesssim \l[\sup_{|y|\le L/2,\, s\le T}\frac{\l\|\wrh_s(y) \r\|_k^2 }{\psi^2(s, y)}\r] \l(\frac{\A L}{2} + \C\r)^{2\eta} \exp\l[2\l( \frac {\wA L}{2} + \wC\r)e^{\wB T}\r] \\
    &\hspace{6cm} \times L\int_0^t \frac{1}{2s} \exp\l(-\frac{L^2}{4s}\r) \, ds,
\end{align*}
from property \eqref{Prop:phi:out}, \eqref{eq:pl:bound} as long as \eqref{eq:lamb:1} is satisfied. Once more, the integral in the above line is of order $e^{-L^2/4T}$ by Lemma \ref{lem:pl:rem:int} with the implied constants depending on $T$.

Finally, we use \eqref{eq:phi:psi:2} from Proposition \ref{prop:phi:psi2} with the same replacements of $\lambda, \wA$ and $\wC$ and deduce
\begin{align*}
S_6 &\lesssim\l[\sup_{y\in \R,\, s\le T}\frac{\l\|\ur_s(y) \r\|^2_k }{\psi^2(s, y)}\r]\int_0^t (t-s)^{-1/2} \int_{|y|>L/2} p_{(t-s)/2}(y-x) \phi^2(x) \frac{\psi^2(s, y)}{\psi^2(t, x)} \l[\A|y|+\C\r]^{2\eta} dyds \\
&\lesssim \l[\sup_{y\in \R,\, s\le T}\frac{\l\|\ur_s(y) \r\|^2_k }{\psi^2(s, y)}\r] \l[ \A^{2\eta} \int_0^t (t-s)^{-1/2} \int_{|y|>L/2} p_{(t-s)/2}(y-x) \phi^2(x) \frac{\psi^2(s, y)}{\psi^2(t, x)} |y-x|^{2\eta} dyds \r. \\
&\l.\hspace{4.2cm} + \l[\A|x|+\C\r]^{2\eta} \int_0^t (t-s)^{-1/2} \int_{|y|>L/2} p_{(t-s)/2}(y-x) \phi^2(x) \frac{\psi^2(s, y)}{\psi^2(t, x)} dyds \r]\\
&\lesssim \l[\sup_{y\in \R,\, s\le T} \frac{\l\|\ur_s(y) \r\|^2_k }{\psi^2(s, y)}\r] \l[ \sqrt{\frac{\A}{\wC \wB- 2\wA^2 e^{\wB T}}} + \sqrt{\frac{\A|x|+\C}{(\wA |x| + \wC) \wB- 2\wA^2 e^{\wB T}}} \r],
\end{align*}
using that $\eta\le 1/4$ and additionally $\lambda< \frac{1}{8T}$ and $\wC\wB >2 \wA^2 e^{\wB T}$.

Now we choose our parameters $\wA, \, \wB, \, \wC$ as follows: 
\begin{equation} \label{choice:wt:ABC:2}
 \wA = \A, \qquad \wB=\mathbf K,\qquad\wC  \wB=  \l(\wA^2 e^{2\wB T}+\lambda^2 L^2\r)\cdot \l( 4 + \mathbf K T\C \r),
\end{equation}
This choice differs from \eqref{choice:wt:ABC} only in that $\wC$ is larger than the previous choice of $\wC$; the choice for $\wA$ and $\wB$ is same as before. It thus follows from the proof of Propositions \ref{prop:u:existence} and \ref{prop:w:existence} that  for a large choice of $\mathbf{K}=\mathbf{K}(k)\ge 1$
\[ \sup_{y\in \R,\, s\le T}\frac{\l\|\ur_s(y) \r\|_k }{\psi(s, y)},\; \sup_{y\in [-L, L],\, s\le T}\frac{\l\|\wrh_s(y) \r\|_k }{\psi(s, y)} <\infty; \]
in fact it can be made less than $1$ when $L$ is chosen very large, depending only on $T$.

Now with a large choice of $\mathbf K$ one has can make $S_1, S_4, S_3, S_6$ smaller than a prescribed quantity.
We now recall that $\A$ and $\C$ are fixed, apply Lemma \ref{lem:pl:rem:int}, and choose $L$ sufficiently large depending on $\A, T$ and $k$ to make the integrals $S_0, S_2, S_5$ also smaller than a prescribed value. Coming back to \eqref{eq:diff:u-w} and taking $\sup$ over $t\le T, \, x\in [-L/2,L/2]$, we obtain for a large choice of $\mathbf{K}, L$ and $0<\lambda<\frac{1}{8T}$
\[ \l\|\ur-\wrh\r\|_{T, k, \lambda, L} \le \frac12\l\|\ur-\wrh\r\|_{T, k, \lambda, L} + 1.\]
Therefore for $|x|\le \frac{L}{4}$ and $t\le T$
\begin{align*}
&\l\|\ur_t(x)-\wrh_t(x)\r\|_k \\
& \le 2 \exp\l[- \lambda \l(\frac L2 -|x|\r)^2\r]  \exp\l((\wA |x| + \wC) e^{\wB t}\r) \\
&\le 2 \exp\left[-\frac{\lambda L^2}{16}+ \frac{\A L}{4}e^{\mathbf KT} +\frac{ \l(\A^2 e^{2\mathbf K T}+\lambda^2 L^2\r)\l( 4 + \mathbf K T\C \r) e^{\mathbf K T}}{\mathbf K}\right]\\
&= 2 \exp\l[-\lambda\l(\frac{1}{16} - \frac{4\lambda(4+\mathbf K T\C) e^{\mathbf K T}}{\mathbf K}\r) L^2+ \frac{\A L}{4}e^{\mathbf KT} +\frac{\A^2 e^{2\mathbf K T}(4+\mathbf K T\C) e^{\mathbf K T}}{\mathbf K}\r].
\end{align*}
Therefore with the choice of 
\[\lambda= \frac{\mathbf K}{128(4+\mathbf K T\C) e^{\mathbf K T}} <\frac{1}{8T},\]
we obtain for $|x|\le \frac{L}{4}$ and $t\le T$
\[ \l\|\ur_t(x)-\wrh_t(x)\r\|_k  \le 2 \exp\l[-\frac{\mathbf K L^2}{32\cdot128(4+\mathbf K T\C) e^{\mathbf K T}}+\frac{\A L}{4}e^{\mathbf KT} +\frac{\A^2 e^{2\mathbf K T}(4+\mathbf K T\C) e^{\mathbf K T}}{\mathbf K} \r], \]
when $L$ is taken sufficiently large depending on $T$. This finishes the proof of the proposition.
\end{proof}

\section{H\"older regularity for $\ur$ and $\wrh$}
In the next few propositions we compute the spatio-temporal H\"older continuity of the random fields $\ur$ and $\wrh$. They will be of paramount importance in a Kolmogorov continuity estimate which will be presented at the end of this section. 

The Assumptions \ref{assuptions} will serve as our standing assumptions in this section.

\begin{prop}\label{prp:u:spa:d}
Fix $T\ge 1$ and $\rho$ as in \eqref{eq:rho}. For all $k\ge 2$, we can find constant $\mathbf{C}_5$ depending only on $\A, T$ and $ k$, such that for all $|x|, |z|\le L$
    \begin{align*}
       \sup_{t\le T} \l\| \ur_t(x) - \ur_t(z) \r\|_k &\le \mathbf{C}_5\,e^{\mathbf{C}_5\,L} \,e^{\mathbf{C}_5\, \C} \,\sqrt{|x-z|}\\
    \end{align*}
holds for all $L\ge 1$.
\end{prop}
\begin{proof}
Assume without loss of generality that $x\le z$. We begin with an application of Minkowski's inequality and obtain
\begin{align*}
    &\l\| \ur_t(x) - \ur_t(z) \r\|_k \\
    &\le \l| \int_\R p_t(y-x) u_0(y) \,dy\, -\, \int_\R p_t(y-z) u_0(z) \,dy \r| \\
    &\quad + \l\| \int_0^t\int_\R p_{t-s}(y-x) b\l(\ur_s(y) \wedge \rho(y)\r) dyds - \int_0^t\int_\R p_{t-s}(y-z) b\l(\ur_s(y) \wedge \rho( y)\r) \,dyds \r\|_k \\
    &\quad + \l\| \int_0^t\int_\R p_{t-s}(y-x) \sigma\l(\ur_s(y) \wedge \rho(y)\r) W(dyds) - \int_0^t\int_\R p_{t-s}(y-z) \sigma\l(\ur_s(y) \wedge \rho(y)\r) W(dyds) \r\|_k \\
    &=:\mathscr{I}_0 + \mathscr{I}_1 + \mathscr{I}_2.
\end{align*}

We now inspect each of the above terms. For $x, y\in [-L, L]$ and $t\le T$ a change of variables gives
\begin{align}\label{eq:I:0:bd}
\begin{split}
    \mathscr{I}_0 &\le \int_\R p_t(y) \l|u_0(y-x) - u_0 (y-z)\r|\, dy \\
    &\lesssim |x-z|\int_\R p_t(y) e^{L+|y|} \, dy \\
    &\lesssim |x-z| e^{L+\frac T2},
\end{split}
\end{align}
appealing to \eqref{eq:ip:ass} in the second line and then Lemma \ref{lem:momgen} in the last.

From the proof of Proposition \ref{prop:u:existence} one can find $\wA, \wB, \wC$ depending on $\rho, k, T$ (see the choices \eqref{choice:wt:ABC}) such that 
\[ \|\ur_s(y)\|_k \le \psi(s,y) = \exp\left(\l[\wA|x|+\wC\r]e^{\wB s}\right).\]
From \eqref{eq:drift:bd} we see that
\begin{align*}
    \mathscr{I}_1 &\le \l\| \int_0^t\int_\R \l[p_{t-s}(y-x) - p_{t-s}(y-z) \r]b\l(\ur_s(y) \wedge \rho(y)\r) dyds \r\|_k \\
    &\le \int_0^t\int_\R \l| p_{t-s}(y-x) - p_{t-s}(y-z) \r| \l\| \ur_s(y) \r\|_k \log[ 1+\rho(y)] \, dyds \\
    &\le \int_0^t ds \int_\R dy  \int_{y-z}^{y-x}d\xi \,\l|\frac{\partial}{\partial \xi} p_{t-s}(\xi) \r|  \exp\l[(\wA|y| + \wC) e^{\wB s}\r] (\A|y|+\C)  .
    \end{align*}
The restriction $y-z\le \xi \le y-x$ necessitates $|y|\le |\xi| + \zeta_{x, z}$ for $\zeta_{x, z} :=\max\l\{|x|, |z| \r\}$, which leads to
    \begin{align}\label{eq:I1}\begin{split}
    \mathscr{I}_1 &\le \A\exp\l[(\wA\zeta_{x, z} + \wC) e^{\wB T}\r]  \int_0^tds\int_\R dy\int_{y-z}^{y-x}d\xi\, \l|\frac{\partial}{\partial \xi} p_{t-s}(\xi) \r|  \exp\l[\wA|\xi|e^{\wB s}\r] |\xi| \\
    &\quad + \exp\l[(\wA\zeta_{x, z} + \wC) e^{\wB T}\r] (\A\zeta_{x, z}+\C)  \int_0^tds\int_\R dy\int_{y-z}^{y-x} d\xi \l|\frac{\partial}{\partial \xi} p_{t-s}(\xi) \r| \exp\l[\wA|\xi|e^{\wB s}\r].
\end{split}
\end{align}
It is easy to check that 
\[ \frac{\partial}{\partial \xi} p_{s}(\xi) = \frac{-\xi}{\sqrt{2\pi}s^{\frac32}} \exp\left(-\frac{\xi^2}{2s}\right).\]
Using the inequality $re^{-r^2/4}\le1$ valid for all $r\ge 0$ we obtain for any $m \ge 0$
\begin{align*}
    &\int_0^t ds\int_\R dy\int_{y-z}^{y-x} d\xi \l|\frac{\partial}{\partial \xi} p_{t-s}(\xi) \r|\exp\l[\wA|\xi|e^{\wB T}\r] |\xi|^m\\
    &\lesssim\int_0^t \frac{ds}{\sqrt{s}} \int_\R d\xi \int_{\xi+x}^{\xi+z}dy \,p_{2s}(\xi) \exp\l[\wA|\xi|e^{\wB T}\r] |\xi|^m \\
    &\lesssim |z-x| \int_0^t \frac{ds}{\sqrt{s}} \int_\R d\xi\,  p_{2s}(\xi) \exp\l[\wA|\xi|e^{\wB T}\r] |\xi|^m\\ 
    & \lesssim_m |z-x|\int_0^tds\, s^{\frac {m-1}{2}}(1+ \wA e^{\wB T}\sqrt{2s})^m\exp\l(\A^2 e^{2\wB T}s\r)\\
    &\lesssim_{m} |z-x| \wA^m e^{\wB m T} \exp\left(\wA^2 e^{2\wB T }T\r)T^{m +\frac12}
\end{align*}
by Lemma \ref{lem:momgen}. Putting this into \eqref{eq:I1} yields
\begin{align}\label{mathscr:I:1:bd}
\begin{split}
    \mathscr{I}_1 &\lesssim  \l( \A \wA e^{\wB  T} T^{\frac32} +(\A\zeta_{x, z}+\C)  \sqrt T\r) \exp\l[(\wA\zeta_{x, z} + \wC) e^{\wB T}+\wA^2 e^{2\wB T }T\r]  |z-x|.
\end{split}
\end{align}

Now we turn our attention to $\mathscr{I}_2$. By Burkholder's inequality, we have
\begin{align}\label{mathscr:I2}
\begin{split}
    \mathscr{I}_2 &\le \sqrt{4k\int_0^t\int_\R \l| p_{t-s}(y-x) - p_{t-s}(y-z) \r|^2 \l\| \ur_s(y) \r\|_k^2 \log^{2\eta}[ 1+\rho(y)]\, dyds} \\
    &\le \sqrt{4k\A^{2\eta} \exp\l[2\wC e^{\wB T}\r] \int_0^t\int_\R \l| p_{s}(y-x) - p_{s}(y-z) \r|^2 \exp\l[2\wA|y| e^{\wB T}\r] |y|^{2\eta}\,dyds} \\
    &\qquad+ \sqrt{4k \C^{2\eta} \exp\l[2\wC e^{\wB T}\r] \int_0^t\int_\R \l| p_{s}(y-x) - p_{s}(y-z) \r|^2 \exp\l[2\wA|y| e^{\wB T}\r] \,dyds}.
\end{split}
\end{align}
For any $a\ge1$ and $0\le\gamma\le1$ \eqref{eq:eta:1/4} gives
\begin{align}\label{eq:planc:1}\begin{split}
    &\int_0^t \int_\R \l|p_s(y-x) - p_s(y-z) \r|^2 e^{2a|y|} |y|^{2\eta}\, dyds  \\
    &= \int_0^t \int_0^\infty \l|p_s(y-x) - p_s(y-z) \r|^2 e^{2ay} y^{2\eta}\, dyds +\int_0^t \int_{-\infty}^0 \l|p_s(y-x) - p_s(y-z) \r|^2  e^{-2ay} (-y)^{2\eta} \, dyds\\
    &\le \int_0^t \int_0^\infty \l|p_s(y-x) - p_s(y-z) \r|^2 e^{4ay}\, dyds + \int_0^t \int_{-\infty}^0 \l|p_s(y-x) - p_s(y-z) \r|^2  e^{-4ay} \, dyds\\
    &\le 2\max(1, e^{-4a(x+z)})\int_0^t \int_\R \l|p_s(y-x) - p_s(y-z) \r|^2 e^{4ay} \,dyds,
\end{split}
\end{align}
from the substitution $w=x+z-y$ in the second integral on the third line. The Fourier transform taken in the variable $y$ shows that
\begin{align}\label{eq:fou:tr}
    \F\big[ye^{ay}p_s(y-x)\big] = e^{-i\xi x} e^{ax} e^{s(i\xi-a)^2/2}.
\end{align}
Plancherel's theorem gives
\begin{align}\label{eq:planc:2}
\begin{split}
    &\int_0^t \int_\R \l|p_s(y-x) - p_s(y-z) \r|^2 e^{2ay} dyds \\
    &= \frac{1}{2\pi} \int_0^t \int_\R \l|e^{-i\xi x} e^{ax} e^{s(i\xi-a)^2/2} - e^{-i\xi z} e^{az} e^{s(i\xi-a)^2/2} \r|^2 dyds \\
    &= \frac{1}{2\pi} \int_0^t e^{sa^2} \int_\R \l|e^{-i\xi x} e^{ax} - e^{-i\xi z} e^{az} \r|^2 e^{-s\xi^2} d\xi ds.
\end{split}
\end{align}
An easy calculation shows that
\begin{align}\label{eq:planc:3}
\begin{split}
    \l|e^{-i\xi x} e^{ax} - e^{-i\xi z} e^{az} \r|^2 &= \l(e^{ax} - e^{az}\r)^2 + 2e^{a(z+x)} \l(1-\cos(\xi(z-x))\r)\\
    &\le e^{2a\zeta_{x, z}}\l[a^2|z-x|^2 + 2\l(1-\cos(\xi(z-x))\r) \r],
\end{split}
\end{align}
here we recall that $\zeta_{x, z}$ is defined to be $\max\l\{|x|, |z| \r\}$. By standard Gaussian scaling, it's evident that
\begin{align}\label{eq:planc:4}
    &\int_0^t \int_\R e^{-s\xi^2} d\xi ds = \int_0^t \sqrt{\frac{\pi}{s}} ds = 2\sqrt{\pi t}.
\end{align}
Breaking up $\R$ into frequency domains $|\xi|<1/|x-z|$ and its complement and using the bound $1-\cos \theta \le \min\{ 2, \theta^2/2\}$ shows  
\begin{align}\label{eq:planc:5}
    \int_0^t \int_\R \l(1-\cos(\xi(z-x))\r) e^{-s\xi^2} d\xi ds \le 4|z-x|,
\end{align}
by Fubini's theorem. Putting \eqref{eq:planc:3} in \eqref{eq:planc:2} and using the bounds \eqref{eq:planc:4} and \eqref{eq:planc:5} and referring to \eqref{eq:planc:1} yields
\begin{align*}
    \int_0^t \int_\R \l|p_s(y-x) - p_s(y-z) \r|^2 e^{2a|y|} \,dyds \le 8e^{Ta^2}e^{4a\zeta_{x, z}} \l[\sqrt{T}a^2|z-x| + 1 \r] |z-x|.
\end{align*}
Choosing $a=2\wA e^{\wB T}$ in the above and referring to \eqref{mathscr:I2} and \eqref{eq:planc:1} allows us to conclude that
\begin{align}\label{mathscr:I:2:bd}
\begin{split}
    \mathscr{I}_2 &\lesssim \sqrt{k} (\A^{\eta} +\C^{\eta}) \exp\l[\wC e^{\wB T}\r] \\
    &\hspace{1.5cm}\sqrt{\exp\l(4T\wA^2e^{2\wB T}\r) \exp\l(8\wA e^{\wB T}\zeta_{x, z}\r) \l[4\sqrt{T}\wA^2e^{2\wB T}|z-x| + 1 \r] |z-x|.}
\end{split}
\end{align}
Combining this with \eqref{eq:I:0:bd}, \eqref{mathscr:I:1:bd} and using our choices \eqref{choice:wt:ABC} for $\wA, \wB, \wC$ completes the proof.
\end{proof}

\begin{prop}\label{prp:u:tempd}
Fix $T\ge 1$ and $\rho$ as in \eqref{eq:rho}. For all $k\ge 2$ , we can find constants $\mathbf{C}_6$  depending only on $\A, T$ and $k$, such that for $0\le r< t\le T$ 
    \begin{align*}
        \sup_{|x|\le L}\l\| \ur_t(x) - \ur_r(x) \r\|_k &\le \mathbf{C}_6\,e^{\mathbf{C}_6\,L} \,e^{\mathbf{C}_6\, \C} \,|t-r|^{\frac14}\\
    \end{align*}
holds for all $L\ge 1$. 
\end{prop}
\begin{proof}
Fix $|x|\le L$ and $0<r<t\le T$. By Minkowski's inequality
\begin{align}\label{eq:u:t:d}
\begin{split}
    &\l\| \ur_t(x) - \ur_r(x) \r\|_p \\
    &\le \Big|(p_t*u_0)(x) - (p_r*u_0)(x)\Big| \\
    &\quad \l\| \int_0^r\int_\R p_{t-s}(y-x) b\l(\ur_s(y) \wedge \rho(y)\r) dyds - \int_0^r\int_\R p_{r-s}(y-x) b\l(\ur_s(y) \wedge \rho(y)\r) dyds \r\|_k \\
    &\quad + \l\| \int_r^t\int_\R p_{t-s}(y-x) b\l(\ur_s(y) \wedge \rho(y)\r) dyds \r\|_k \\
    &\quad + \l\| \int_0^r\int_\R p_{t-s}(y-x) \sigma\l(u_s(y) \wedge \rho(y)\r) W(dyds) - \int_0^r\int_\R p_{r-s}(y-x) \sigma\l(\ur_s(y) \wedge \rho(y)\r) W(dyds) \r\|_k \\
    &\quad + \l\| \int_r^t\int_\R p_{t-s}(y-x) \sigma\l(\ur_s(y) \wedge \rho(y)\r) W(dyds) \r\|_k\\
    &=: \mathscr{J}_0 + \mathscr{J}_1 + \mathscr{J}_2 + \mathscr{J}_3 + \mathscr{J}_4.
\end{split}
\end{align}
We will simplify each term in the display above one by one. An easy coupling and assumption \eqref{eq:ip:ass} gives for all $|x|\le L$
\begin{align}\label{eq:J:0:fin}
\begin{split}
    \mathscr{J}_0 
    &\le \l| \E^x\l[u_0(B_t) - u_0(B_r)\r] \r|\\
    &\le \E^x\l[e^{|B_t|+|B_r|} \l|B_t - B_r\r|\r] \\
    &\le \E\l[e^{|B_t-B_r|} \l|B_t - B_r\r|\r] \E^x\l[e^{2|B_r|} \r] \\
    &\lesssim 2e^{2L+2T} \E\l[e^{|B_t-B_r|} \l|B_t - B_r\r|\r] \\
    &\lesssim (1+\sqrt{T}) \exp\l(2L+\frac{5T}{2}\r) \sqrt{t-r}.
\end{split}
\end{align}
We used the independence of Brownian increments in the third line and then applied Lemma \ref{lem:momgen} twice on the last two lines.

We will choose $\wA, \wB, \wC$ as in \eqref{choice:wt:ABC}. Jensen's inequality applied to the term $\mathscr{J}_1$ together with Proposition \ref{prop:u:existence} gives
\begin{align}\label{eq:mathscr:J:1}
\begin{split}
    \mathscr{J}_1 &\le \int_0^r\int_\R \l| p_{t-s}(y-x) - p_{r-s}(y-x) \r| \l\| \ur_s(y) \r\|_k \log [ 1 + \rho(y) ] dyds \\
    &\le \int_0^r\int_\R \l| p_{t-s}(y-x) - p_{r-s}(y-x) \r| \exp\l[(\wA|y| + \wC) e^{\wB s}\r] (\A|y|+\C)  dyds \\
    &\le \A \exp\l[ (\wA|x| + \wC) e^{\wB T}\r] \\
    &\hspace{3cm} \times\int_0^r\int_\R \l| p_{t-s}(y-x) - p_{r-s}(y-x) \r| \exp\l[\A|y-x| e^{\wB T}\r] |y-x| dyds \\
    &\quad + (\A|x|+\C) \exp\l[(\wA|x| + \wC) e^{\wB T}\r] \\
    &\hspace{3cm} \times\int_0^r\int_\R \l| p_{t-s}(y-x) - p_{r-s}(y-x) \r| \exp\l[\wA|y-x| e^{\wB T}\r] dyds.
\end{split}
\end{align}
For any $m\ge 0$ and $a>0$, we estimate the integral
\begin{align}\label{eq:p:spdif:1}
    \int_0^r\int_\R \l| p_{t-s}(y) - p_{r-s}(y) \r| |y|^m e^{a|y|} dyds.
\end{align}
This can be upper-bounded as
\begin{align}\label{eq:p:spdif:2}
\begin{split}
    &2\int_0^r \int_\R \l| \int_{r-s}^{t-s} \frac{\partial}{\partial \tau} p_\tau(y) d\tau \r| |y|^m e^{ay} dyds \\
    &\le \int_0^r ds\int_\R dy \int_{r-s}^{t-s}d\tau \l| \frac{y^2}{\tau^2} - \frac{1}{\tau} \r| p_\tau(y)|y|^m e^{ay}  \\
    &\le \int_0^r ds \int_\R dy\int_{r-s}^{t-s}d\tau \frac{p_\tau(y)}{\tau^2} |y|^{m+2} e^{ay}  + \int_0^r ds\int_\R dy \int_{r-s}^{t-s} d\tau\frac{p_\tau(y)}{\tau} |y|^m e^{ay} .
\end{split}
\end{align}
For $n\ge 1$ and $m\ge 0$, we use Fubini's theorem and Lemma \ref{lem:momgen} to obtain
\begin{align*}
\begin{split}
    \int_0^r \int_\R \int_{r-s}^{t-s} p_\tau(y) \frac{|y|^{m}}{\tau^n} e^{ay} d\tau dyds &= \int_0^r ds \int_{r-s}^{t-s}d\tau \frac{1}{\tau^n} \int_\R dy p_\tau(y) |y|^{m} e^{ay}  \\
    &\lesssim_{m} (1+a\sqrt{T})^m e^{a^2T/2} \int_0^r \int_{r-s}^{t-s} \frac{\tau^{m/2}}{\tau^n} d\tau ds.
\end{split}
\end{align*}
Put this bound in \eqref{eq:p:spdif:2} to get
\begin{align}\label{eq:p:spdif:3}
\begin{split}
    &\int_0^r\int_\R \l| p_{t-s}(y) - p_{r-s}(y) \r| |y|^m e^{a|y|} dyds \lesssim_{m} (1+a\sqrt{T})^{m+2}  e^{a^2T/2} \int_0^r \int_{r-s}^{t-s} \tau^{m/2-1} d\tau ds,
\end{split}
\end{align}
where the hidden constants are as dictated by the Lemma \ref{lem:momgen}. If $m=1$, then by the Mean Value Theorem
\begin{align*}
    \int_0^r \int_{r-s}^{t-s} \frac{1}{\sqrt \tau} \,d\tau ds &= 2 \int_0^r\l[ \sqrt{t-s} - \sqrt{r-s}\r] \,ds \\
    &\le |t-r| \int_0^r \frac{1}{\sqrt{r-s}} ds \\
    &= 2\sqrt{r}(t-r).
\end{align*}
On the other hand, if $m=0$, then the inequality $\log (1+x) \le \sqrt{x}$ for all $x\ge$ shows
\begin{align*}
    \int_0^r \int_{r-s}^{t-s} \tau^{-1} d\tau ds &= \int_0^r \log \frac{t-s}{r-s} ds \\
    &= \int_0^r \log\l[ 1 + \frac{t-r}{s}\r] ds \\
    &\le \int_0^r \sqrt{\frac{t-r}{s}} \,ds \\
    &\le 2\sqrt{r(t-r)}.
\end{align*}
Combining the two preceding cases for $m$ with \eqref{eq:p:spdif:3}, \eqref{eq:p:spdif:1} and \eqref{eq:mathscr:J:1} after plugging the value $a=\wA e^{\wB T}$ results into
\begin{align}\label{mathscr:J:1:fin}
\begin{split}
    \mathscr{J}_1 &\lesssim \sqrt{T} \l(\A(\sqrt{T}+ |x|) + \C\r) \l( 1 + \wA e^{\wB T}\sqrt{T}\r)^3 \exp\l[ (\wA|x| + \wC) e^{\wB T} + \frac{\wA^2e^{2\wB T}T}{2}\r] \sqrt{|t-r|}.
\end{split}
\end{align}

Next we analyze the term $\mathscr{J}_2$. Triangle inequality and Lemma \ref{lem:momgen} gives
\begin{align}\label{mathscr:J:2:fin}
\begin{split}
    \mathscr{J}_2 &\le \int_r^t\int_\R p_{t-s}(y-x) \l\|  \ur_s(y) \r\|_k \log[1+ \rho(y)] dyds \\
    &\le \int_r^t\int_\R p_{t-s}(y-x) \exp\l[(\wA|y| + \wC) e^{\wB s}\r] (\A|y|+\C) \, dyds \\
    &\le \A \exp\l[(\wA|x| + \wC) e^{\wB T}\r] \int_r^t\int_\R p_{t-s}(y-x) \exp\l[\wA|y-x| e^{\wB T}\r] |y-x| dyds \\
    &\hspace{0.6cm}+ (\A|x|+\C) \exp\l[(\wA|x| + \wC) e^{\wB T}\r]\int_r^t\int_\R p_{t-s}(y-x) \exp\l[\wA|y-x| e^{\wB T}\r] dyds \\
    &\lesssim \l[\A\sqrt{T} (1+\wA e^{\wB T}\sqrt{T}) + \l(\A|x| + \C\r) \r] \exp\l[ (\wA|x| + \wC) e^{\wB T} + \frac{\wA^2 e^{2\wB T}T}{2}\r] |t-r|.
\end{split}
\end{align}

We now move on to $\mathscr{J}_3$. From Burkholder's inequality it follows that
\begin{align}\label{mathscr:J:3}
\begin{split}
    \mathscr{J}_3 &\le \sqrt{4k \int_0^r\int_\R \l| p_{t-s}(y-x) - p_{r-s}(y-x) \r|^2 \l\| \ur_s(y) \r\|_k^2 \log^{2\eta}[1+\rho(y)] \, dyds} \\
    &\le \A^\eta \exp\l[(\wA|x|+\wC) e^{\wB T}\r] \sqrt{4k \int_0^r\int_\R \l| p_{t-s}(y) - p_{r-s}(y) \r|^2 \exp\l[2\wA|y| e^{\wB T}\r] |y|^{2\eta} \,dyds} \\
    &\qquad+ (\A|x|+\C)^\eta \exp\l[(\wA|x|+\wC) e^{\wB T}\r] \sqrt{4k \int_0^r\int_\R \l| p_{t-s}(y) - p_{r-s}(y) \r|^2 \exp\l[2\wA|y| e^{\wB T}\r] dyds}.
\end{split}
\end{align}
Note that \eqref{eq:eta:1/4} allows us to bound
\begin{align}\label{eq:t:plan:1}
\begin{split}
    &\int_0^r\int_\R \l| p_{t-s}(y) - p_{r-s}(y) \r|^2 e^{2a|y|} |y|^{2\eta} dyds \\
    &= \int_0^r\int_0^\infty \l| p_{t-s}(y) - p_{r-s}(y) \r|^2 e^{2ay} y^{2\eta}\, dyds + \int_0^r\int_{-\infty}^0 \l| p_{t-s}(y) - p_{r-s}(y) \r|^2 e^{-2ay} (-y)^{2\eta}\, dyds \\
    &\le \int_0^r\int_0^\infty \l| p_{t-s}(y) - p_{r-s}(y) \r|^2 e^{4ay}\, dyds + \int_0^r\int_{-\infty}^0 \l| p_{t-s}(y) - p_{r-s}(y) \r|^2 e^{-4ay}\, dyds \\
    &\le 2\int_0^r\int_\R \l| p_{t-s}(y) - p_{r-s}(y) \r|^2 e^{4ay}\, dyds.
\end{split}
\end{align}
By Plancherel's Theorem (recall \eqref{eq:fou:tr}) we have
\begin{align*}
\begin{split}
    2\int_0^r\int_\R \l| p_{t-s}(y) - p_{r-s}(y) \r|^2 e^{2ay}\, dyds &= \frac{1}{\pi} \int_0^r \int_\R \l|e^{(t-s)(i\xi-a)^2/2} - e^{(r-s)(i\xi-a)^2/2} \r|^2 d\xi ds.
\end{split}
\end{align*}
A simple calculation shows
\begin{align}\label{eq:t:plan:2}
\begin{split}
    &\frac{1}{\pi} \int_0^r \int_\R \l|e^{(t-s)(i\xi-a)^2/2} - e^{(r-s)(i\xi-a)^2/2} \r|^2 d\xi ds \\
    &=\frac{1}{\pi} \int_\R \l|e^{(t-r)(i\xi-a)^2/2} - 1 \r|^2 \int_0^r e^{-(r-s)(\xi^2-a^2)} ds d\xi \\
    &\le \frac{e^{Ta^2}}{\pi} \int_\R \l|e^{(t-r)(i\xi-a)^2/2} - 1 \r|^2 \frac{1-e^{-r\xi^2}}{\xi^2} d\xi.
\end{split}
\end{align}
The complex number $z=(t-r)(i\xi-a)^2/2$ has real part $\text{Re} (z) = (t-r)(a^2 - \xi^2)/2$, and subadditivity of complex integral gives
\begin{align}\label{eq:t:plan:3}
\begin{split}
    |e^{z} -1| &= |z\int_0^1 e^{uz} du| \\
    &\le |z| \int_0^1 e^{u\text{Re}(z)} du \\
    &= |z| \int_0^1e^{-u(t-r)(\xi^2-a^2)/2} du \\
    &\le \frac{(t-r) (a^2 + \xi^2)}{2} e^{Ta^2/2} \int_0^1e^{-u(t-r)\xi^2/2} du \\
    &= e^{Ta^2/2} \frac{(a^2 + \xi^2)}{\xi^2} \l(1-e^{-(t-r)\xi^2/2}\r),
\end{split}
\end{align}
in the fourth line we used that $t-r\le T$. By considering the case of $|\xi|^2<1/r$ and its complement separately it is easy to show for $0\le r\le T$
\begin{align*}
    \frac{1-e^{-r\xi^2}}{\xi^2} \le \frac{1+T}{1+\xi^2}.
\end{align*}
Returning to \eqref{eq:t:plan:2} we get the bound
\begin{align}\label{eq:t:plan:4}
\begin{split}
    &\le \frac{e^{2Ta^2}(1+T)}{\pi} \int_\R \frac{(a^2 + \xi^2)^2}{\xi^4} \l(1-e^{-(t-r)\xi^2/2}\r)^2 \frac{1}{1+\xi^2} d\xi \\
    &\le \frac{2a^4e^{2Ta^2}(1+T)}{\pi} \int_\R \frac{\min\l\{(t-r)^2\xi^4/4, 1\r\}}{\xi^4(1+\xi^2)} d\xi + \frac{2e^{2Ta^2}(1+T)}{\pi} \int_\R \frac{\min\l\{(t-r)^2\xi^4/4, 1\r\}}{1+\xi^2} d\xi.
\end{split}
\end{align}
Splitting the integrals into regions $|\xi| < \sqrt{2}(t-r)^{-1/2}$ and it's complement, we obtain
\begin{align*}
    \int_0^\infty \frac{\min\l\{(t-r)^2\xi^4/4, 1\r\}}{\xi^4(1+\xi^2)} d\xi &\le \frac{(t-r)^2}{4}\left[\int_{|\xi| > \sqrt{2}(t-r)^{-1/2}} \frac{1}{\xi^2} d\xi +  \int_{|\xi| < \sqrt{2}(t-r)^{-1/2}} \frac{1}{(1+\xi^2)} d\xi\right] \\
    &\le \frac{(t-r)^{5/2}}{4\sqrt{2}} + \frac{(t-r)^{3/2}}{2}.
\end{align*}
This same method leads to
\begin{align*}
    \int_0^\infty \frac{\min\l\{(t-r)^2\xi^4/4, 1\r\}}{1+\xi^2} d\xi &\le \int_{\xi > \sqrt{2}(t-r)^{-1/2}} \frac{d\xi}{\xi^2}  + \frac{(t-r)^2}{4} \int_{\xi < \sqrt{2}(t-r)^{-1/2}} \frac{\xi^4 d\xi}{(1+\xi^2)} \\
    &\le \frac{(t-r)^{1/2}}{\sqrt 2} + \frac{(t-r)^2}{4} \int_{\xi < 2(t-r)^{-1/2}} \xi^2 \frac{\xi^2}{(1+\xi^2)} d\xi \\
    &\le \frac{(t-r)^{1/2}}{\sqrt 2} + \frac{2(t-r)^{1/2}}{3}.
\end{align*}
The preceding two calculations, when put together with \eqref{eq:t:plan:4}, result in
\begin{align*}
 \int_0^r\int_\R \l| p_{t-s}(y) - p_{r-s}(y) \r|^2 e^{2a|y|} dyds 
    \lesssim a^4e^{2Ta^2} \l[(t-r)^{5/2} + (t-r)^{3/2}\r] + e^{2Ta^2} (t-r)^{1/2},
\end{align*}
and therefore, inequalities \eqref{eq:t:plan:1} and \eqref{mathscr:J:3} let us conclude that
\begin{align}\label{mathscr:J:3:fin}
\begin{split}
    \mathscr{J}_3 &\lesssim \exp\l[(\wA|x| + \wC) e^{\wB T} + 8T\wA^2e^{2\wB T}\r] \\
    &\hspace{1cm} \sqrt{4k [\A^{\eta} +(\A|x|+\C)^{2\eta}]^2 \l[\wA^4e^{4\wB T}\l((t-r)^{5/2} + (t-r)^{3/2}\r) + (t-r)^{1/2}\r]}.
\end{split}
\end{align}
We are left with the last term $\mathscr{J}_4$. Again Burkholder's inequality and Lemma \ref{lem:momgen} give
\begin{align} \label{mathscr:J:4:fin}\begin{split}
    \mathscr{J}_4 &\le \sqrt{ 4k\int_r^t\int_\R p^2_{t-s}(y-x) \l\| \ur_s(y) \r\|_k^2 \log^{2\eta}[1 +\rho(y)]\, dyds} \\
    &\le \A^\eta \exp\l[(\wA|x|+\wC) e^{\wB T} \r] \sqrt{ 4k\int_r^t\int_\R p^2_{t-s}(y) \exp\l[2\wA|y|e^{\wB T}\r] |y|^{2\eta}\, dyds}\\
    &\quad + (\A|x|+\C)^\eta \exp\l[(\wA|x|+\wC) e^{\wB T} \r] \sqrt{ 4k \int_r^t\int_\R p^2_{t-s}(y) \exp\l[2\wA|y|e^{\wB T}\r]\, dyds} \\
    &\le \exp\l[(\wA|x|+\wC) e^{\wB T} \r] \sqrt{ 4k \int_r^t \frac{1}{2\sqrt{\pi(t-s)}} \int_\R p_{(t-s)/2}(y) \exp\l[2\wA|y|e^{\wB T}\r] |y|^{2\eta}\, dyds }\\
    &\quad + (\A|x|+\C)^\eta \exp\l[(\wA|x|+\wC) e^{\wB T} \r] \sqrt{ 4k \int_r^t \frac{1}{2\sqrt{\pi(t-s)}} \int_\R p_{(t-s)/2}(y) \exp\l[2\wA|y|e^{\wB T}\r] \, dyds }\\
    &\lesssim \sqrt{k} \l[ \A^\eta\l(\frac{T}{2}\r)^{\frac\eta2} \l(1+\frac{\sqrt{T}\wA e^{\wB T}}{2} \r)^{\eta} + (\A|x|+\C)^\eta \r] \exp\l[(\wA|x|+\wC) e^{\wB T} +\frac{T \wA^2e^{2\wB T}}{2}\r]|t-r|^{\frac14}
\end{split}
\end{align}

The estimates \eqref{eq:J:0:fin}, \eqref{mathscr:J:1:fin}, \eqref{mathscr:J:2:fin}, \eqref{mathscr:J:3:fin}, and \eqref{mathscr:J:4:fin} put together in \eqref{eq:u:t:d}, and restricting $|x|\le L$ , with our choice of $\wA, \wB, \wC$ as in \eqref{choice:wt:ABC}, proves the time-H\"older bound for $\ur$. This completes the proof of the proposition.
\end{proof}

Now we move on to the H\"older regularity of $\wrh$. Let us begin with
\begin{prop}\label{prp:w:spa:d}
Fix $T\ge 1$ and $\A$ in \eqref{eq:rho}. For all $k\ge 2$, we can find constant $\mathbf{C}_7$ depending only on $\A, T$ and $ k$, such that for $|x|, |z|\le L$
    \begin{align*}
        \sup_{t\le T}\l\| \wrh_t(x) - \wrh_t(z) \r\|_k &\le \mathbf{C}_7\, e^{\mathbf{C}_7\,L}\, e^{\mathbf{C}_7 \,\C}\, \sqrt{|x-z|}
    \end{align*}
holds for any $\C\le L$ and $L$ sufficiently large depending only on $\A, k$ and $T$.
\end{prop}
\begin{proof}
Without loss of generality, we assume $x\le z$. An application of Minkowski's inequality results in
\begin{align}\label{eq:mathscr:Q}
\begin{split}
    &\l\| \wrh_t(x) - \wrh_t(z) \r\|_k \\
    &\le \l| \int_{-L}^{L} \pl_t(x, y) u_0(y)\, dy - \int_{-L}^{L} \pl_t(z, y) u_0(y) \,dy \r| \\
    &\quad + \l\| \int_0^t\int_{-L/2}^{L/2} \pl_{t-s}(x, y) b\l(\ur_s(y) \wedge \rho(y)\r) dyds - \int_0^t\int_{-L/2}^{L/2} \pl_{t-s}(z, y) b\l(\ur_s(y) \wedge \rho( y)\r) \,dyds \r\|_k \\
    &\quad + \l\| \int_0^t\int_{-L/2}^{L/2} \pl_{t-s}(x, y) \sigma\l(\ur_s(y) \wedge \rho(y)\r) W(dyds) - \int_0^t\int_{-L/2}^{L/2} \pl_{t-s}(z, y) \sigma\l(\ur_s(y) \wedge \rho(y)\r) W(dyds) \r\|_k \\
    &=:\mathscr{Q}_0 + \mathscr{Q}_1 + \mathscr{Q}_2.
\end{split}
\end{align}

We now inspect each of the above terms. The next calculation is inspired by Lemma 2.1 of \cite{foon-jose-kim-2023}. Define the periodic extension of $u_0$ to the real line by
\begin{align*}
    u_0^{(L)}(x) = u_0(x-2kL) \qquad \text{for } x\in[-L+2kL, L+2kL],
\end{align*}
for each $k\in\Z$. This is a continuous periodic extension since we assumed $u_0$ is symmetric around $0$. Observe that
\begin{align}\label{mathscr:Q0}
\begin{split}
    \mathscr{Q}_0 &= \l| \int_{-L}^L \pl_t(x,y)u_0^{(L)}(y)\, dy - \int_{-L}^L \pl_t(z, y) u_0^{(L)}(y) \,dy \r| \\
    &= \l| \sum_{k\in\Z} \int_{-L+2kL}^{L+2kL} p_t(y-x) u_0^{(L)}(y-2kL) \, dy - \sum_{k\in\Z} \int_{-L+2kL}^{L+2kL} p_t(y-z) u_0^{(L)}(y-2kL) \r| \,dy \\
    &= \l| \sum_{k\in\Z} \int_{-L+2kL}^{L+2kL} \l[p_t(y-x) - p_t(y-z) \r] u_0^{(L)}(y) \,dy \r| \\
    &= \l| \int_{\R} p_t(y) \l[u_0^{(L)}(y+x) - u_0^{(L)}(y+z) \r] \,dy \r| \\
    &\le \int_{\R} p_t(y) \l| u_0^{(L)}(y+x) - u_0^{(L)}(y+z) \r| \,dy \\
    &\lesssim e^{2L} |x-z| \\
\end{split}
\end{align}
for all $t\le T$. On the first line we used the fact that $u_0\equiv u_0^{(L)}$ on $[-L, L]$. We changed the variables on the second and fourth lines and used the periodicity of $u_0^{(L)}$ on the third line. The periodicity of $u_0^{(L)}$ justifies the last line along with the assumption $x, z\in [-L,L]$ and \eqref{eq:ip:ass}.

From the proof of Proposition \ref{prop:w:existence} one can find $\wA, \wB, \wC$ depending on $\A, \C, k, T$ (see the choices \eqref{choice:wt:ABC}) such that 
\[ \|\wrh_s(y)\|_k \le \psi(s,y) = \exp\left(\l[\wA|x|+\wC\r]e^{\wB s}\right).\]
Using \eqref{eq:drift:bd} and \eqref{eq:rho} we obtain
\begin{align}\label{mathscr:Q1}
\begin{split}
    \mathscr{Q}_1 &\le \l\| \int_0^t\int_{-L/2}^{L/2} \l|\pl_{t-s}(x, y) - \pl_{t-s}(z, y) \r| b\l(\wrh_s(y) \wedge \rho(y)\r) dyds \r\|_k \\
    &\le \l(\frac{\A L}{2}+\C\r) \exp\l[\l( \frac {\wA L}{2} + \wC\r)e^{\wB T}\r] \int_0^t\int_{-L}^{L} \l|\pl_{s}(x, y) - \pl_{s}(z, y) \r| dyds \\
    &\lesssim \sqrt{T} \l(\frac{\A L}{2}+\C\r) \exp\l[\l( \frac {\wA L}{2} + \wC\r)e^{\wB T}\r] |x-z|.
\end{split}
\end{align}
We used Lemma C.2 of \cite{athr-butk-le-mytn} on the last line. Now we turn our attention to $\mathscr{Q}_2$. Applying Burkholder's inequality we get
\begin{align}\label{mathscr:Q2}
\begin{split}
    \mathscr{Q}_2 &\le \sqrt{4k\int_0^t\int_{-L/2}^{L/2} \l| \pl_{t-s}(x, y) - \pl_{t-s}(z, y) \r|^2 \l\| \wrh_s(y) \r\|_k^2 \log^{2\eta}[ 1+\rho(y)]\, dyds} \\
    &\lesssim \sqrt{k}\l(\frac{\A L}{2}+\C\r)^{\eta} \exp\l[\l( \frac {\wA L}{2} + \wC\r)e^{\wB T}\r] \sqrt{\int_0^t\int_{-L}^{L} \l| \pl_{s}(x, y) - \pl_{s}(z, y) \r|^2 dyds} \\
    &\lesssim \sqrt{k}\l(\frac{\A L}{2}+\C\r)^{\eta} \exp\l[\l( \frac {\wA L}{2} + \wC\r)e^{\wB T}\r] \sqrt{|x-z|},
\end{split}
\end{align}
by Lemma 3.1 of \cite{athr-jose-muel}. Note that the aforementioned lemma works with $L=1$, but the scaling $(2.7)$ in that paper gives the same estimates as when $L=1$. Combining \eqref{mathscr:Q0}, \eqref{mathscr:Q1} and \eqref{mathscr:Q2} into \eqref{eq:mathscr:Q}, and using our choices \eqref{choice:wt:ABC} for $\wA, \wB, \wC$ proves the assertion.
\end{proof}

\begin{prop}\label{prp:w:tempd}
Fix $T\ge 1$ and $\A$ in \eqref{eq:rho}. For all $k\ge 2$, we can find constant $\mathbf{C}_8$ depending only on $\A, T$ and $k$, such that for $0\le r< t\le T$ 
\begin{align*}
    \sup_{|x|\le L}\l\| \wrh_t(x) - \wrh_r(x) \r\|_k &\le \mathbf{C}_8\, e^{\mathbf{C}_8\, L}\, e^{\mathbf{C}_8\, \C}\, |t-r|^{\frac14}
\end{align*}
holds for any $\C\le L$ and $L$ sufficiently large depending only on $\A, k$ and $T$.\end{prop}
\begin{proof}
Fix $|x|\le L$ and $0\le r<t\le T$. One has by Minkowski's inequality
\begin{align}\label{eq:w:t:d}
\begin{split}
    &\l\| \wrh_t(x) - \wrh_r(x) \r\|_p \\
    &\le \l|\int_{-L}^{L} \pl_t(x, y) u_0(y)\, dy - \int_{-L}^{L} \pl_r(x, y) u_0(y) \,dy \r| \\
    &\quad + \l\| \int_0^r\int_{-L/2}^{L/2} \pl_{t-s}(x, y) b\l(\wrh_s(y) \wedge \rho(y)\r) dyds - \int_0^r\int_{-L/2}^{L/2} \pl_{r-s}(x, y) b\l(\wrh_s(y) \wedge \rho(y)\r) dyds \r\|_k \\
    &\quad + \l\| \int_r^t \int_{-L/2}^{L/2} \pl_{t-s}(x, y) b\l(\wrh_s(y) \wedge \rho(y)\r) dyds \r\|_k \\
    &\quad + \l\| \int_0^r \int_{-L/2}^{L/2} \pl_{t-s}(x, y) \sigma\l(\wrh_s(y) \wedge \rho(y)\r) W(dyds) - \int_0^r\int_{-L/2}^{L/2} \pl_{r-s}(x, y) \sigma\l(\wrh_s(y) \wedge \rho(y)\r) W(dyds) \r\|_k \\
    &\quad + \l\| \int_r^t\int_{-L/2}^{L/2} \pl_{t-s}(x, y) \sigma\l(\wrh_s(y) \wedge \rho(y)\r) W(dyds) \r\|_k\\
    &=: \mathscr{R}_0 + \mathscr{R}_1 + \mathscr{R}_2 + \mathscr{R}_3 + \mathscr{R}_4.
\end{split}
\end{align}
We will simplify each term in the display above, one by one.

Let us start with the first term. We follow the proof of Lemma 2.2 of \cite{foon-jose-kim-2023}. Define $(\pl_r* u_0)(x) = f(x)$. As $u_0$ is symmetric around $0$, the function $f$ is also a symmetric and continuous periodic function. We can define its periodic extension to the real line obviously as
\begin{align*}
    f^{(L)}(x) = f(x-2kL) \qquad \text{for } x\in[-L+2kL, L+2kL],
\end{align*}
for each $k\in\Z$. Note that for $y, z\in[-L, L]$ using \eqref{eq:ip:ass} it is clear that (see also \eqref{eq:I:0:bd})
\begin{align*}
    \Big| f^{(L)}(y) - f^{(L)}(z) \Big| = \Big| f(y) - f(z) \Big| \le C e^{2L} |y-z|,
\end{align*}
for some constant $C$ depending on $T$. Now if $y\in[-L+2kL, L+2kL]$ and $z\in[-L+2mL, L+2mL]$ for $k,m\in\Z$ then we can write $y=y_0\le y_1 = (2k_1+1)L < y_2 = (2k_2+1)L< \cdots < y_{n-1} = (2k_{n-1}+1)L \le z=y_n$ for some $n\ge0$. The above bound gives
\begin{align}\label{eq:per:lip}
    \Big| f^{(L)}(y) - f^{(L)}(z) \Big| = \Big| \sum_{i=0}^{n-1} f^{(L)}(y_{i+1}) - f^{(L)}(y_{i}) \Big| \le C e^{2L} \sum_{i=0}^{n-1} y_{i+1}-y_i = C e^{2L} |y-z|.
\end{align}

From properties of the periodic semigroup one obtains
\begin{align}\label{mathscr:R:0}
\begin{split}
    \mathscr{R}_0 
    &=\l| (\pl_{t-r} * f)(x) - f(x) \r| \\
    &=\l| \int_{-L}^L\sum_{k\in\Z} p_{t-r}(y-x+2kL) f(y)\, dy - \int_{-L}^L\sum_{k\in\Z} p_{t-r}(y-x+2kL) f(x)\, dy \r| \\
    &\le \int_{-L}^L\sum_{k\in\Z} p_{t-r}(y-x+2kL) \Big|f(y) - f(x) \Big|\, dy \\
    &=\int_{-L+2kL}^{L+2kL}\sum_{k\in\Z} p_{t-r}(y-x) \Big|f(y-2kL) - f(x) \Big|\, dy \\
    &=\int_{-L+2kL}^{L+2kL}\sum_{k\in\Z} p_{t-r}(y-x) \Big|f^{(L)}(y) - f^{(L)}(x) \Big|\, dy \\
    &=\int_{\R} p_{t-r}(y-x) \Big|f^{(L)}(y) - f^{(L)}(x) \Big|\, dy \\
    &\lesssim_T e^{2L} \int_{\R} p_{t-r}(y-x) |y-x|\, dy \\
    &\lesssim_T e^{2L} \sqrt{|t-r|}.
\end{split}
\end{align}
On the fifth line we replaced $f(y-2kL)$ by $f^{(L)}(y)$ because $f^{(L)}$ is a $2L$-periodic extension of $f$ and also replaced $f(x)$ by $f^{(L)}(x)$ as $|x|\le L$. The seventh line is thanks to \eqref{eq:per:lip}. The last line follows from Lemma \ref{lem:momgen}.

We will choose $\wA, \wB, \wC$ as in \eqref{choice:wt:ABC}. Jensen's inequality applied to the term $\mathscr{R}_1$ along with Proposition \ref{prop:w:existence} gives
\begin{align}\label{mathscr:R:1}
\begin{split}
    \mathscr{R}_1 &\le \int_0^r\int_{-L/2}^{L/2} \l| \pl_{t-s}(x,y) - \pl_{r-s}(x, y) \r| \l\| \wrh_s(y) \r\|_k \log [ 1 + \rho(y) ] dyds \\
    &\le \l(\frac{\A L}{2}+\C\r) \exp\l[\l( \frac {\wA L}{2} + \wC\r)e^{\wB T}\r] \int_0^r\int_{-L}^{L} \l| \pl_{t-s}(x,y) - \pl_{r-s}(x, y) \r| dyds \\
    &\lesssim \sqrt{T}\l(\frac{\A L}{2}+\C\r) \exp\l[\l( \frac {\wA L}{2} + \wC\r)e^{\wB T}\r] \sqrt{|t-r|}.
\end{split}
\end{align}
Once more, we used Lemma C.2 of \cite{athr-butk-le-mytn} on the last line. Next we analyze the term $\mathscr{R}_2$. By Lemma \ref{lem:momgen} 
\begin{align}\label{mathscr:R:2}
\begin{split}
    \mathscr{R}_2 &\le \int_r^t\int_{-L/2}^{L/2} \pl_{t-s}(x,y) \l\|  \wrh_s(y) \r\|_k \log[1+ \rho(y)] dyds \\
    &\lesssim \l(\frac{\A L}{2}+\C\r) \exp\l[\l( \frac {\wA L}{2} + \wC\r)e^{\wB T}\r] \int_r^t\int_{-L/2}^{L/2} \pl_{t-s}(x,y) dyds \\
    &\lesssim \sqrt{T}\l(\frac{\A L}{2}+\C\r) \exp\l[\l( \frac {\wA L}{2} + \wC\r)e^{\wB T}\r] |t-r|
\end{split}
\end{align}

Next we move on to $\mathscr{R}_3$. Burkholder's inequality gives
\begin{align}\label{mathscr:R:3}
\begin{split}
    \mathscr{R}_3 &\le \sqrt{4k \int_0^r\int_{-L/2}^{L/2} \l| \pl_{t-s}(x, y) - \pl_{r-s}(x, y) \r|^2 \l\| \wrh_s(y) \r\|_k^2 \log^{2\eta}[1+\rho(y)] \, dyds} \\
    &\lesssim \sqrt{k} \l(\frac{\A L}{2}+\C\r)^\eta \exp\l[\l( \frac {\wA L}{2} + \wC\r)e^{\wB T}\r]  \sqrt{\int_0^r\int_{-L}^{L} \l| \pl_{t-s}(x, y) - \pl_{r-s}(x, y) \r|^2 \, dyds} \\
    &\lesssim \sqrt{k} \l(\frac{\A L}{2}+\C\r)^\eta \exp\l[\l( \frac {\wA L}{2} + \wC\r)e^{\wB T}\r] |t-r|^\frac{1}{4}.
\end{split}
\end{align}
On the last line, we applied Lemma 3.1 of \cite{athr-jose-muel}. See also the note after \eqref{mathscr:Q2}. We are left with the last term $\mathscr{R}_4$. Again, Burkholder's inequality gives
\begin{align} \label{mathscr:R:4}\begin{split}
    \mathscr{R}_4 &\le \sqrt{ 4k\int_r^t\int_{-L/2}^{L/2} \l|\pl_{t-s}(x,y)\r|^2 \l\| \wrh_s(y) \r\|_k^2 \log^{2\eta}[1 +\rho(y)]\, dyds} \\
    &\qquad \lesssim \sqrt{k}\l(\frac{\A L}{2}+\C\r)^\eta \exp\l[\l( \frac {\wA L}{2} + \wC\r)e^{\wB T}\r] \sqrt{ \int_r^t \int_{-L}^{L} \l|\pl_{t-s}(x,y)\r|^2 \, dyds} \\
    &\qquad \lesssim \sqrt{k}\l(\frac{\A L}{2}+\C\r)^\eta \exp\l[\l( \frac {\wA L}{2} + \wC\r)e^{\wB T}\r] |t-s|^\frac{1}{4},
\end{split}
\end{align}
again, we used Lemma 3.1 of \cite{athr-jose-muel} on the last line. The estimates \eqref{mathscr:R:0}, \eqref{mathscr:R:1}, \eqref{mathscr:R:2}, \eqref{mathscr:R:3}, and \eqref{mathscr:R:4} when put together in \eqref{eq:w:t:d}, along with the condition $|x|\le L$ and our choice of $\wA, \wB, \wC$ as in \eqref{choice:wt:ABC} proves the desired time-H\"older bound for $\ur$.
\end{proof}

Now we are in the position to prove the main result of this section. The next proposition is crucial for the proof of the main theorem.

\begin{prop}\label{prop:diff:sup}
    Fix $T\ge 1$ and $\A$ as in \eqref{eq:rho}. We can find constant $\mathbf{C}_{10}, \mathbf{C}_{11}$ depending only on $\A$ and $T$ such that 
    \begin{align*}
       \bP\left(\sup_{|x|\le \frac{L}{4},\, t\le T}\l| \ur_t(x) - \wrh_t(x)\r|> 1 \right) \le \mathbf{C}_{10} \exp\left(-  L\right)
    \end{align*}
    for any $\C\le \min\l\{ 1, \mathbf{C}_{11} \r\} L$ and for all $L$ large enough also depending on $\A, T$.
\end{prop}
\begin{proof} We divide both the spatial region $\l[-\frac L4, \frac L4\r]$ and time region $[0, T]$ into intervals of length $\exp( - \mathbf DL)$, where we will choose $\mathbf D\ge1$ later. Let us enumerate the endpoints of the spatial subintervals as $x_1, x_2,\cdots$ and the endpoints of the temporal subintervals as $t_1, t_2,\cdots$. It is then easy to see that 
\begin{align}\label{eq:diff:sup}
\begin{split}
&\bP\left(\sup_{|x|\le \frac{L}{4},\, t\le T}\l| \ur_t(x) - \wrh_t(x)\r|>1 \right) \\
& \le \sum_{i=1}^{\frac{TL}{2}\lfloor e^{\mathbf D L}\rfloor} \;\sum_{j=1}^{\frac{TL}{2}\lfloor e^{\mathbf D L}\rfloor} \bP\left(\sup_{x\in [x_i, x_{i+1}],\, t\in [t_j,t_{j+1}]}\l| \ur_t(x) - \wrh_t(x)\r|>1 \right) \\
& \le\sum_{i, j} \bP\left(\l|\ur_{t_j}(x_i) -\wrh_{t_j}(x_i)\r| >\frac13\right) +\sum_{i,j} \bP\left(\sup_{x\in [x_i, x_{i+1}],\, t\in [t_j,t_{j+1}]}\l| \ur_t(x) - \ur_{t_j}(x_i)\r| >\frac13\right)\\
&\qquad \qquad \sum_{i,j} \bP\left(\sup_{x\in [x_i, x_{i+1}],\, t\in [t_j,t_{j+1}]}\l| \wrh_t(x) - \wrh_{t_j}(x_i)\r| >\frac13\right)
\end{split}
\end{align}
Using Propositions \ref{prp:u:spa:d}, \ref{prp:u:tempd}, \ref{prp:w:spa:d}, \ref{prp:w:tempd} and Kolmogorov continuity theorem (see proof of Lemma 6.2 in \cite{conu-jose-khos}), we can find a constant $\mathbf{C}_9\ge1$ depending on $\A, T, k$, and $0<\mu <\frac14$ (not depending on $k$) such that for $k\ge 10$
\begin{align}\label{eq:u:w:con}
\begin{split}
\l\|\sup_{x\in [x_i, x_{i+1}],\, t\in [t_j,t_{j+1}]}\l| \ur_t(x) - \ur_{t_j}(x_i)\r| \r\|_k &\le \mathbf{C}_9 e^{\mathbf{C}_9 L} e^{\mathbf{C}_9 \C} \exp\left(-\mu \mathbf D L\right),\\
\l\|\sup_{x\in [x_i, x_{i+1}],\, t\in [t_j,t_{j+1}]}\l| \wrh_t(x) - \wrh_{t_j}(x_i)\r| \r\|_k &\le \mathbf{C}_9 e^{\mathbf{C}_9 L} e^{\mathbf{C}_9 \C} \exp\left(-\mu \mathbf D L \right).
\end{split}
\end{align}
Choose and fix $\mathbf D  = \frac{3}{\mu}\mathbf C_9\ge1$. Let $\mathbf{C}_{11}= \frac{C_4}{2\mathbf C_9 (C_2+C_3)}$ and recall that we may assume that $\mathbf{C}_2, \mathbf{C}_3\ge1$ (see Proposition \ref{prop:u-w:diff}). Set $\C\le \min\l\{ 1, \mathbf{C}_{11} \r\} L$. There are at most $Te^{3\mathbf D L}$ terms in the first double sum in the last line of \eqref{eq:diff:sup}. With the preceding choices the aforementioned sum is bounded by
\begin{align*}
    \mathbf{C}_1^k \exp\l(\mathbf C_2 kL + \mathbf C_3 k\C-\frac{\mathbf{C_4} kL^2}{\C} + 3 \mathbf DL \r) \le \mathbf{C}_1^k \exp\l(- L \r)
\end{align*}
for any $k\ge1+\frac{9}{\mu}$ which we fix for the entire calculation. Note all the constants above depend on $k$, but now there is no conflict since $k$ is fixed depending only on $\mu$. The remaining two double sums in \eqref{eq:u:w:con} are bounded by
\begin{align*}
    2\cdot3^k\mathbf{C}^k_9 \exp\Big(k\mathbf{C}_9 L + k\mathbf{C}_9 \C -k\mu \mathbf D L + 3 \mathbf DL \Big) \le 2\cdot3^k \mathbf{C}^k_9 \exp\left(-L \right)
\end{align*}

Both of the above calculations combine to yield the proposition for some constant $\mathbf{C}_{10}$ that depends only on $\A, T$. This completes the proof of the proposition.
\end{proof}

\section{Growth of $\wrh$}
Consider the random field $\wl_t(x),\,t\le T,\, x\in \l[-L, L\r]$ defined as
\begin{align}\label{eq:wl_t}
\begin{split}
    \wl_t(x) = \int_{-L}^L \pl_t(x, y) u_0(y) &+ \int_0^t\int_{-L/2}^{L/2} \pl_{t-s}(x, y) \, b\l(\wl_s(y) \r) \, dyds \\
    &+ \int_0^t\int_{-L/2}^{L/2} \pl_{t-s}(x, y)\, \sigma\l(\wl_s(y) \wedge \rho(y)\r) W(dyds),
\end{split}
\end{align}
with the tempered initial data $u_0$ as in the introduction.

In the next proposition we will show that $\wl$ exists for all time by revisiting the arguments of \cite{jose-ovha-she}. In fact, we show something stronger. 
\begin{prop} \label{prop:wl:grow} 
Suppose \ref{assuptions} are satisfied. Fix $T\ge 1$. There exists a universal constant $\widetilde C>0$ and a constant $C_T>0$ depending only on $T$ such that for any fixed constant $\mathbf{C}_0>0$ we have
\[ \bP\left(\sup_{|x|\le L, \, t\le T} \l|\wl_t(x)\r| > 2^{\mathbf{C}_0 L}\right) \le \frac{(1+C_T)^3\widetilde C}{\mathbf{C}_0^3} \frac{1}{L^2},\]
for all $L$ large enough depending on $\mathbf C_0,\, T$ and the initial profile $u_0$.
\end{prop}
\begin{proof}
Fix any $n\ge1$, to be prescribed later. As in \cite{jose-ovha-she} consider the evolution of $\wl$ between {\it levels} $2^n$. To this end fix a large $m_0$ (we can choose $m_0$ so that $\log(2^{m_0}) > 32^2$, see assumption 1.1(3) and Lemma A.3 in \cite{jose-ovha-she}) and define 
\begin{align}\label{eq:wl_t:n}
\begin{split}
    \wln_t(x) &= 
    2^n+\int_0^t\int_{-L/2}^{L/2} p^{(L)}_{t-s}(x,y) \, b\l(\wln_s(y) \r) dyds \\
    &\hspace{0.7cm}+ \int_0^t\int_{-L/2}^{L/2} p^{(L)}_{t-s}(x,y)\, \sigma\l(\wln_s(y) \wedge \rho(y) \wedge 2^{n+m_0}\r) W(dyds)\\
&=: 2^n+D_n(t,x)+ N_n(t,x)
\end{split}
\end{align}
From this point we follow the proof of Theorem 1.1 (2) in \cite{jose-ovha-she} closely.
Let 
 \[ t_n := \frac{2^{n+6}}{b(2^{n-4})}.\]
The proof of Theorem 1.1(2) of \cite{jose-ovha-she} can be modified using Assumption \ref{assuptions}$(3)$ to obtain a universal constant $\widetilde C>0$ such that
\begin{align}\label{eq:main:tail}
\begin{split}
 \bP\left(\sup_{\substack{|x|\le L\\ t\le t_n}}|N_n(t,x)|> 2^{n-5}\right)& \lesssim L \left[\frac{2^{n-4}}{b(2^{n-4})}\right]^4 \\
&\le \frac{\widetilde C L}{n^4},
\end{split}
\end{align}
and thus \cite{jose-ovha-she} shows that with probability at least $1 -  \frac{\widetilde C L}{n^4}$ we have 
\[\sup_{|x|\le L, t\le t_n} |\wln_t(x)|\le 2^{n+m_0}.\] 
 Let $I$ be such that 
\[\sum_{i=0}^{I-1} t_{n+im_0} \le T <\sum_{i=0}^{I} t_{n+im_0}   .\]
It is easy to check that $C_T^{(1)}n \le I+1\le C_T^{(2)} n$, where $C_T^{(i)}$ are positive constants depending only on $T$ for all $n\ge1$.
Next we observe
\begin{align*}
\prod_{i=0}^{I}\bP\left(\sup_{\substack{|x|\le L
\\ t\le t_{n+im_0}}}|N_{n+im_0}(t,x)|\le 2^{n+im_0-5}\right) & \ge \prod_{i=0}^{I}\left[1-\frac{\widetilde C L}{(n+im_0)^4}\right] \\
&\ge  1-\sum_{i=0}^{\infty}\frac{\widetilde C L}{(n+im_0)^4} \\
&\ge 1- \frac{(1+C^{(2)}_Tm_0)^3\widetilde C}{\mathbf C_0^3 L^2}
\end{align*}
if we choose $n= \frac {\mathbf{C}_0L}{1+C^{(2)}_Tm_0}$. Since $u_0$ is tempered and increasing
\begin{align*}
    \sup_{L\ge0} u_0(L) \exp\l(-\frac{1}{2}\frac {(\log 2)\mathbf{C}_0}{(1+C^{(2)}_Tm_0)} L \r) = \|u_0\|^{\text{tem}}_{\frac {(\log 2)\mathbf{C}_0}{2(1+C^{(2)}_Tm_0)} } <\infty.
\end{align*}
This condition and other assumptions on $u_0$ guarantee that for $|x|\le L$
\begin{align*}
    u_0(x) \le u_0(L) &\le \|u_0\|^{\text{tem}}_{\frac {(\log 2)\mathbf{C}_0}{2(1+C^{(2)}_Tm_0)}} \exp\l(\frac {(\log 2)\mathbf{C}_0}{2(1+C^{(2)}_Tm_0)} L \r) \\
    &\le \exp\l(\frac {(\log 2)\mathbf{C}_0}{(1+C^{(2)}_Tm_0)} L \r)
\end{align*}
when $L$ is chosen sufficiently large, depending only on $T$, $\mathbf C_0$ and the entire profile $u_0$, therefore we conclude that $2^n\ge u_0(x)$ for all $|x|\le L$.

The preceding along with the Markov property of $\wl$ and Mueller's comparison principle shows (refer to the proof of Theorem 1.1(2) of \cite{jose-ovha-she}) that with probability $1- (1+C^{(2)}_Tm_0)^3\mathbf{C}_0^{-3}\widetilde C L^{-2}$ the function $\wl$ does not reach level $2^{n + (I +1)m_0} \le 2^{(1+C_T^{(2)}m_0)n} = 2^{\mathbf{C}_0L}$ by time $T$. The proposition is now proven.
\end{proof}

\section{Completion of the proof of Theorem \ref{th:main} }
Let $\epsilon>0$ be fixed. Recall from \eqref{eq:rho} that  $\rho( x) = \exp (\A|x|+\C) - 1$. We will now choose the constants $\A,\, \C$ appropriately.

For any $L_0\ge1$ (to be fixed large), union bound gives
\begin{align*}
& \bP\left(\ur_t(x) > \rho(x) -1 \text{ for some } x\in \R \text{ and } t\le T \right) \\
& \le \bP\left(\ur_t(x) > \rho(x) -1 \text{ for some } x\in \l[-\frac{L_0}{4}, \frac{L_0}{4}\r]  \text{ and } t\le T \right) \\
&\quad + \sum_{L=L_0+1}^{\infty}\bP\left(|\ur_t(x)- \wrh_t(x)| > 1 \text{ for some } x\in \l[-\frac{L}{4}, \frac{L}{4} \r]\setminus \l[-\frac{(L-1)}{4}, \frac{(L-1)}{4}\r], \text{ and } t\le T \right) \\
& \quad + \sum_{L=L_0+1}^{\infty}\bP\left(\wrh_t(x) > \rho(x) -2 \text{ for some } x\in \l[-\frac{L}{4}, \frac{L}{4} \r]\setminus \l[-\frac{(L-1)}{4}, \frac{(L-1)}{4}\r], \text{ and } t\le T \right) \\
&=: \mathrm{P}_1 + \mathrm{P}_2 + \mathrm{P}_3.
\end{align*}
We now bound each of the terms above. 

Note that by the drift comparison theorem of \cite{geis-mant} it follows that $\wrl\le \wl$. We start with $\mathrm{P}_3$. 
Let $\A=8\log2$ and put $\mathbf{C}_0 = 1$ in Proposition \ref{prop:wl:grow} to obtain
\begin{align*}
    \mathrm{P}_3 &\quad \le \sum_{L=L_0+1}^{\infty}\bP\left(\wrh_t(x) > \exp \l( \frac{\A(L-1)}{4} + \C\r) -3, \text{ for some } x\in\l[-\frac{L}{4}, \frac{L}{4}\r], \text{ and } t\le T \right) \\
    &\quad \le \sum_{L=L_0+1}^{\infty} \bP\left(\wl_t(x) > \exp \l( 2(\log 2)(L-1)\r) -3 \text{ for some } x\in\l[-\frac{L}{4}, \frac{L}{4}\r], \text{ and } t\le T \right) \\
    &\quad \le \sum_{L=L_0+1}^{\infty} \bP\left(\wl_t(x) > 2^L \text{ for some } x\in\l[-L, L\r], \text{ and } t\le T \right) \\
    &\quad \le (1+C_T)^3\widetilde C \sum_{L=L_0+1}^{\infty} \frac{1}{L^2}  \\
    &\quad < \epsilon/4,
\end{align*}
whenever $L_0\ge L_1(T)$ for some $L_1$ depending on $T$.

Now we turn to $\mathrm P_1$. Set $\C = \min\l\{ 1, \mathbf C_{11}\r\} L_0$ for the constant $\mathbf C_{11}$ as in Proposition \ref{prop:diff:sup}. Applying Propositions \ref{prop:diff:sup} and \ref{prop:wl:grow} with $\mathbf C_0 = \frac{1}{2} \min\l\{ 1, \mathbf C_{11}\r\}$ we obtain
\begin{align*}
    \mathrm P_1 &\le \bP\left(\ur_t(x) > e^{\C} -2 \text{ for some } x\in \l[-\frac{L_0}{4}, \frac{L_0}{4}\r]  \text{ and s} t\le T \right) \\
    &\le \bP\left( |\ur_t(x) - w_t^{(\rho, L_0)}(x)| > 1 \text{ for some } x\in \l[-\frac{L_0}{4}, \frac{L_0}{4}\r]  \text{ and } t\le T \right) \\
    &\qquad+\bP\left(w_t^{(\rho, L_0)}(x) > \exp\Big( \min\l\{ 1, \mathbf C_{11}\r\} L_0 \Big) -3 \text{ for some } x\in \l[-\frac{L_0}{4}, \frac{L_0}{4}\r]  \text{ and } t\le T \right) \\
    &\le \bP\left( |\ur_t(x) - w_t^{(\rho, L_0)}(x)| > 1 \text{ for some } x\in \l[-\frac{L_0}{4}, \frac{L_0}{4}\r]  \text{ and } t\le T \right) \\
    &\qquad+\bP\left(w^{(L_0)}_t(x) >2^{\mathbf C_0L_0} \text{ for some } x\in \l[-L_0, L_0\r]  \text{ and } t\le T \right) \\
    &\le \mathbf{C}_{10} \exp\left(-  L_0\right) + \frac{(1+C_T)^3\widetilde C}{\mathbf{C}_0^3} \frac{1}{L_0^2} \\
    &< \epsilon/2,
\end{align*}
for all $L_0\ge L_2(T)$ for some $L_2$ depending on $T$.

Finally, with the above choice we have $\C \le \min\l\{ 1, \mathbf C_{11}\r\} L$ for all $L\ge L_0+1$ and thus the Proposition \ref{prop:diff:sup} gives
\begin{align*}
    \mathrm{P}_2 &\le \sum_{L=L_0+1}^{\infty} \bP\left(\l|\ur_t(x)- \wrh_t(x) \r| > 1 \text{ for some } x\in\l[-\frac{L}{4}, \frac{L}{4}\r], \text{ and } t\le T \right) \\
    &\le \mathbf{C}_{10} \sum_{L=L_0+1}^\infty \exp\l( -L\r) \\
    &< \epsilon/4,
\end{align*}
for all $L_0\ge L_3(T)$ for some $L_3$ depending on $T$.

Choose and fix an $L_0$ to be the maximum of $L_1(T),\, L_2(T),\, L_3(T)$. As a consequence of these choices and the preceding calculations, we deduce
\begin{align*}
& \bP\left(\ur_t(x) < \rho(x) \text{ for all } x\in \R \text{ and all } t\le T \right) \ge 1 - \epsilon,
\end{align*}
for the function
\begin{align*}
    \rho(x) = \exp\l( \A|x| + \C \r) - 1 = \exp\Big( 8\log 2|x| + \min\l\{ 1, \mathbf C_{11}\r\} L_0 \Big) - 1 .
\end{align*}
The argument so far has given us only some random field solution with arbitrarily high probability on a fixed space-time rectangle $[0, T]\times\R$. We now patch these solutions appropriately and argue that this yields a consistent, globally defined random field and also that it solves \eqref{eq:mild} almost surely.

Let $\epsilon_n$ be a summable sequence. Find $T_n\uparrow\infty$, and a corresponding increasing sequence of functions $\rho_n$ from the preceding proof such that for the stopping times
\begin{align*}
    \theta_n:= \inf\{t>0: u_t^{(\rho_n)}(x) > \rho_n(x) \text{ for some } x\in\R\},
\end{align*}
we have $\bP(T_n>\theta_n)\le \epsilon_n$. Define $\tau_n=\theta_n \wedge T_n$. Thanks to pathwise uniqueness of solutions $u_t^{(\rho_n)}(x)$ up to time $t\le T_n$ (see Proposition \ref{prop:u:existence}) we have
\begin{align}\label{eq:she:r:cons}
    u_t^{(\rho_{n+1})}(x) = u_t^{(\rho_n)}(x) \text{ on the event } \{ t< \tau_{n}\}.
\end{align}
Furthermore, on $\{ t< \tau_{n}\}$ it follows that
\begin{align*}
    u_t^{(\rho_n)}(x) \le \rho_n(x) \le \rho_{n+1}(x),
\end{align*}
whence $\tau_n\le \theta_{n+1}$ and since $T_n\le T_{n+1}$
\begin{align*}
    \tau_{n+1} \ge \tau_{n} \qquad \text{a.s.}
\end{align*}
The sequence $\epsilon_n$ is summable and $T_n\uparrow\infty$, thus the Borel-Cantelli lemma gives $\theta_n \rightarrow \infty$, and as a consequence $\tau_n\uparrow\infty$ almost surely. These considerations allow us to define $u_t(x)$ unambiguously as
\begin{align}\label{eq:she:def:loc}
    u_t(x) := \lim_{n\to\infty}u_{t}^{(\rho_n)}(x).
\end{align}
We now argue why $u_t(x)$ is qualified to be a \textit{mild solution} (see \eqref{eq:mild}). To begin with, observe that Proposition \ref{prop:u:existence} asserts that for $t\le T_n$, $u^{(\rho_n)}_{t}(x)$ satisfies the mild formulation
\begin{align}\label{eq:mild:she:r}
\begin{split}
    u^{(\rho_n)}_t(x) = (p_{t} * u_0)(x) & + \int_0^{t} \int_\R p_{{t}-s}(y-x) b\l(u^{(\rho_n)}_{s}(y) \wedge \rho_n(y)\r) dyds \\
    &+ \int_0^{t}\int_\R p_{t-s}(y-x) \sigma\l(u^{(\rho_n)}_s(y) \wedge \rho_n(y) \r) W(dyds),
\end{split}
\end{align}
almost surely.

Fix any $t, x$. As $\tau_n\uparrow\infty$, we have
\begin{align}\label{eq:lim:dr}
    \lim_{n\to\infty} \int_0^{t} \int_\R p_{{t}-s}(y-x) b\l(u^{(\rho_n)}_{s}(y) \wedge \rho_n(y)\r) dyds = \int_0^{t} \int_\R p_{{t}-s}(y-x) b\l(u_s(y)\r) dyds,
\end{align}
almost surely. The reason being the consistency \eqref{eq:she:r:cons} assures that the integrands $p_{t-s}(y-x) b\l(u^{(\rho_n)}_{s}(y) \wedge \rho_n(y)\r)$ are all eventually equal to $p_{{t}-s}(y-x)b(u_s(y))$, a.s.

Next we localize the stochastic integrals using the localizing sequence $\tau_n$. Let $t\le T_{n_0}$. It is easy to see that the following is a predictable family of integrands for each $n\ge n_0$
\begin{align*}
    p_{t-s}(y-x) \sigma\l(u^{(\rho_n)}_s(y) \wedge \rho_n(y) \r) \Ind_{\{s\le \tau_n\}} = p_{t-s}(y-x) \sigma\l(u_s(y) \r) \Ind_{\{s\le \tau_n\}}.
\end{align*}
Fix any $0\le r\le t\le T_{n_0}$. Using \cite[Proposition 2.10(ii)]{revu-yor} twice for the Walsh Martingale measures we obtain for all $n\ge n_0$
\begin{align*}
    &\int_0^{r \wedge \tau_n} \int_\R p_{t-s}(y-x) \sigma\l(u^{(\rho_n)}_s(y) \wedge \rho_n(y) \r) W(dyds) \\
    &= \int_0^{r} \int_\R p_{t-s}(y-x) \sigma\l(u^{(\rho_n)}_s(y) \wedge \rho_n(y) \r) \Ind_{\{s\le \tau_n\}} W(dyds) \\
    &=\int_0^{r} \int_\R p_{t-s}(y-x) \sigma\l(u_s(y) \r) \Ind_{\{s\le \tau_n\}} W(dyds) \\
    &=\int_0^{r\wedge \tau_n} \int_\R p_{t-s}(y-x) \sigma\l(u_s(y) \r) W(dyds).
\end{align*}
Take limits $n\to\infty$ and put $r=t$ to obtain
\begin{align}\label{eq:lim:no}
    \lim_{n\to\infty} \int_0^{t}\int_\R p_{t-s}(y-x) \sigma\l(u^{(\rho_n)}_s(y) \wedge \rho_n(y) \r) W(dyds) = \int_0^{t}\int_\R p_{t-s}(y-x) \sigma\l(u_s(y) \r) W(dyds),
\end{align}
almost surely.

Take limits $n\to\infty$ in \eqref{eq:mild:she:r} and appeal to \eqref{eq:lim:dr}, \eqref{eq:lim:no} and the definition \eqref{eq:she:def:loc} to obtain that $u$ solves \eqref{eq:mild}, almost surely.

Now we come to the uniqueness. Let $u$ be the solution we constructed above. It is implicit in the proof that $u$ belongs to $C^{a}_{\text{exp}}$ for $a=8\log2$. Suppose $v$ is another global strong mild solution to \eqref{eq:SHE} in the same space, and is continuous in both $t$ and $x$. Fix $T$. Note that the sample paths of $v$ are a priori dominated by $e^{a|x|+c}$ with $c$ dependent on the path and $T$. Given $\epsilon>0$, we can find non-random $c>0$ large enough such that for all $t\le T$ 
\begin{align*}
    \bP\l( u_t(x) >e^{a|x|+c} \text{ or } v_t(x) >e^{a|x|+c} \text{ for some } t\le T, x\in\R \r) < \epsilon.
\end{align*}
In particular, since both $u$ and $v$ are mild solutions to \eqref{eq:SHE} they must also solve the same equation \eqref{eq:SHE:rho} for $\rho(x)=e^{a|x|+c}+1$ and $t\le T, x\in\R$, with probability at least $1-\epsilon$. Consequently, pathwise uniqueness of solutions to \eqref{eq:SHE:rho} reveals that $\bP(u_t(x)= v_t(x) \text{ for all } t\le T, x\in\R)\ge1-\epsilon$. Next an appeal to the arbitrariness of $\epsilon$ shows that $u_t(x)= v_t(x)$ almost surely on $(t, x)\in [0, T]\times\R$. The arbitrariness of $T>0$ immediately yields that $u_t(x)\equiv v_t(x)$ for all times $t\ge0, x\in\R$ because we assumed that $u$ and $v$ are global solutions. The proof of the theorem is complete.\qed

\section{Appendix}
The forthcoming lemma is used throughout the paper.
\begin{lem} \label{lem:momgen}
    Let $X\sim N(0, \sigma^2)$ be a centered Normal random variable with variance $\sigma^2$. For any $a\ge 0$ and non-negative real number $\gamma \ge0$, the following bounds hold:
\begin{align*}
    \E\l[ |X|^{\gamma} e^{a|X|} \r] &\lesssim_{\gamma} \sigma^{\gamma} (1+a\sigma)^{\gamma} e^{a^2\sigma^2/2}.
\end{align*}
\end{lem}
\begin{proof}
The symmetry of the distribution of $X$ around $0$ gives
    \begin{align*}
        \E\l[ |X|^{\gamma} e^{a|X|} \r] 
        &=\frac{2}{\sqrt{2\pi \sigma^2}}\int_0^\infty y^{\gamma} e^{ay} e^{-y^2/2\sigma^2} dy \\
        &= \frac{2}{\sqrt{2\pi \sigma^2}}e^{a^2\sigma^2/2} \int_0^\infty y^{\gamma} e^{-(y-a\sigma^2)^2/2\sigma^2} dy \\
        &\le 2e^{a^2\sigma^2/2} \E\l[\l|a\sigma^2 + \sigma Z\r|^{\gamma}\r] \\
        &\le 2e^{a^2\sigma^2/2} \sigma^{\gamma} \E\l[(|Z|+1)^{\gamma}\r] (1+ a\sigma)^{\gamma},
    \end{align*}
where $Z \sim N(0,1)$. In the last inequality we used the easy bound $(c+d) \le (1+c)(1+d)$ for any non-negative $c$ and $d$.
\end{proof}

We prove a routine lemma next.

\begin{lem}\label{lem:tem:reg}
    Given a non-negative, tempered function $u_0\in C_{\text{tem}}(\R)$, we can find a tempered function $f\in C_{\text{tem}}(\R)$ such that the following properties hold.
    \begin{enumerate}
        \item $u_0\le f$
        \item $f$ is symmetric around the origin
        \item $f$ is non-decreasing on $[0, \infty)$
        \item $f$ is locally Lipschitz and for each $x, y\in [-L, L]$ satisfies
    \begin{align*}
        |f(x) -f(y)| \lesssim e^{L} |x-y|,
    \end{align*}
    for all $L\ge0$.
    \end{enumerate}
\end{lem}
\begin{proof}
    Consider $g$ defined on $[0,\infty)$ by
    \begin{align*}
        g(x) = 2\sup_{|y|\le x+1} u_0(y).
    \end{align*}
    Consider the integers $k\ge0$ and define the sequence $g(k)$ and then linearly interpolate it as 
    \begin{align*}
        f(x):= (k+1-x)g(k) + (x-k)g(k+1) \qquad\text{ for } x\in[k,\, k+1].
    \end{align*}
    Extend $f$ in a symmetric fashion to the negative real line. By construction $(2)$ and $(3)$ holds. Clearly, for $x\in[k, k+1]$
    \begin{align}\label{eq:ufg}
        u_0(x) \le g(k) \le f(x) \le g(k+1).
    \end{align}
    The first two inequalities above prove $(1)$. 
    

    From the form of $f$ one reads off the slopes on $[k, k+1]$ to be $g(k+1)-g(k)$, and hence on that interval $f$ is Lipschitz with Lipschitz constant at most $g(k+1)$. Let $L\ge0$. On $|x|\le L$ we bound the Lipschitz constant of $f$ by
    \begin{align*}
        g(\lfloor L \rfloor +1) \le 2\sup_{|y|\le L+2} u_0(y) \le 2\|u_0\|^{\text{tem}}_1 e^{L+2},
    \end{align*}
    proving $(4)$. 
    
    We are done if we prove that $f$ is tempered. The running supremum of a tempered function is always tempered, so $g$ is tempered. Using the last inequality in the above line for any $\lambda>0$ and $x\in[k, k+1]$ we obtain
    \begin{align*}
        f(x) e^{-\lambda |x|} \le g(k+1) e^{-\lambda k} \le e^{\lambda } g(k+1) e^{-\lambda (k+1)}
    \end{align*}
    which shows that $\|f\|^{\text{tem}}_\lambda \le e^{\lambda} \|g\|^{\text{tem}}_\lambda$ proving $(4)$. All the assertions in the Lemma are thus proven.
\end{proof}

The next lemma is elementary.
\begin{lem}\label{lem:pl:rem:int}
    Let $a,t\ge0$. For all $\alpha\ge-2$ we have 
    \begin{align*}
        \int_0^t s^\alpha e^{-a/s} ds \le \frac{t^{\alpha+2}}{a} e^{-a/t}.
    \end{align*}
\end{lem}
\begin{proof}
    Using the substitution $a/s=u$ gives
    \begin{align*}
        \int_0^t s^\alpha e^{-a/s} ds = a^{\alpha+1} \int_{a/t}^\infty (1/u)^{\alpha+2} e^{-u} du \le \frac{t^{\alpha+2}}{a} e^{-a/t},
    \end{align*}
    proving the assertion.
\end{proof}

\subsection{Acknowledgements:} M.J. was partially supported by ANRF grants CRG/2023/002667, ARGM/2025/-
002380/MTR and a CPDA grant from the Indian Statistical Institute. 

\subsection{AI Disclosure:} No AI was used in researching or writing this manuscript. After preparing the manuscript, ChatGPT was used to find mathematical errors before submission. The few typos and minor errors identified by ChatGPT were also corrected manually by the authors.

\def\cprime{$'$}


\begin{bibdiv}
\begin{biblist}

\bib{athr-butk-le-mytn}{article}{
      author={Athreya, Siva},
      author={Butkovsky, Oleg},
      author={L{\'e}, Khoa},
      author={Mytnik, Leonid},
       title={Well-posedness of stochastic heat equation with distributional drift and skew stochastic heat equation},
        date={2024},
     journal={Communications on Pure and Applied Mathematics},
      volume={77},
      number={5},
       pages={2708\ndash 2777},
}

\bib{athr-jose-muel}{article}{
      author={Athreya, Siva},
      author={Joseph, Mathew},
      author={Mueller, Carl},
       title={Small ball probabilities and a support theorem for the stochastic heat equation},
        date={2021},
        ISSN={0091-1798},
     journal={Ann. Probab.},
      volume={49},
      number={5},
       pages={2548\ndash 2572},
         url={https://doi.org/10.1214/21-aop1515},
      review={\MR{4317712}},
}

\bib{balan-jime-sard}{article}{
      author={Balan, Raluca~M.},
      author={Jim{\'e}nez, Juan~J.},
      author={Quer-Sardanyons, Llu{\'i}s},
       title={Global well-posedness for hyperbolic {SPDEs} with non-lipschitz coefficients driven by space-time {L{\'e}vy} white noise},
        date={2025},
     journal={arXiv preprint arXiv:2511.23420},
      eprint={2511.23420},
         url={https://arxiv.org/abs/2511.23420},
}

\bib{chen-foon-huan-sali}{article}{
      author={Chen, Le},
      author={Foondun, Mohammud},
      author={Huang, Jingyu},
      author={Salins, Michael},
       title={Global solution for superlinear stochastic heat equation on {$\Bbb R^d$} under {O}sgood-type conditions},
        date={2025},
        ISSN={0951-7715,1361-6544},
     journal={Nonlinearity},
      volume={38},
      number={5},
       pages={Paper No. 055026},
         url={https://doi.org/10.1088/1361-6544/add3b2},
      review={\MR{4904500}},
}

\bib{chen-huan}{article}{
      author={Chen, Le},
      author={Huang, Jingyu},
       title={Superlinear stochastic heat equation on {$\Bbb{R}^d$}},
        date={2023},
        ISSN={0002-9939,1088-6826},
     journal={Proc. Amer. Math. Soc.},
      volume={151},
      number={9},
       pages={4063\ndash 4078},
         url={https://doi.org/10.1090/proc/16436},
      review={\MR{4607649}},
}

\bib{conu-jose-khos}{article}{
      author={Conus, Daniel},
      author={Joseph, Mathew},
      author={Khoshnevisan, Davar},
       title={On the chaotic character of the stochastic heat equation, before the onset of intermittency},
        date={2013},
     journal={The Annals of Probability},
      volume={41},
      number={3B},
       pages={2225\ndash 2260},
}

\bib{conu-khos}{article}{
      author={Conus, Daniel},
      author={Khoshnevisan, Davar},
       title={On the existence and position of the farthest peaks of a family of stochastic heat and wave equations},
        date={2012},
        ISSN={0178-8051},
     journal={Probab. Theory Related Fields},
      volume={152},
      number={3-4},
       pages={681\ndash 701},
         url={http://dx.doi.org/10.1007/s00440-010-0333-4},
      review={\MR{2892959}},
}

\bib{spde-utah}{book}{
      author={Dalang, Robert},
      author={Khoshnevisan, Davar},
      author={Mueller, Carl},
      author={Nualart, David},
      author={Xiao, Yimin},
       title={A minicourse on stochastic partial differential equations},
      series={Lecture Notes in Mathematics},
     address={Berlin},
        date={2009},
      volume={1962},
        ISBN={978-3-540-85993-2},
      review={\MR{1500166 (2009k:60009)}},
}

\bib{dala-khos-zhan}{article}{
      author={Dalang, Robert~C.},
      author={Khoshnevisan, Davar},
      author={Zhang, Tusheng},
       title={Global solutions to stochastic reaction-diffusion equations with super-linear drift and multiplicative noise},
        date={2019},
        ISSN={0091-1798,2168-894X},
     journal={Ann. Probab.},
      volume={47},
      number={1},
       pages={519\ndash 559},
         url={https://doi.org/10.1214/18-AOP1270},
      review={\MR{3909975}},
}

\bib{bond-groi}{article}{
      author={Fern\'andez~Bonder, Julian},
      author={Groisman, Pablo},
       title={Time-space white noise eliminates global solutions in reaction-diffusion equations},
        date={2009},
        ISSN={0167-2789,1872-8022},
     journal={Phys. D},
      volume={238},
      number={2},
       pages={209\ndash 215},
         url={https://doi.org/10.1016/j.physd.2008.09.005},
      review={\MR{2516340}},
}

\bib{foon-jose-kim-2023}{article}{
      author={Foondun, Mohammud},
      author={Joseph, Mathew},
      author={Kim, Kunwoo},
       title={Small ball probability estimates for the {H}\"{o}lder semi-norm of the stochastic heat equation},
        date={2023},
     journal={Probability Theory and Related Fields},
      volume={185},
      number={1--2},
       pages={553\ndash 613},
         url={https://doi.org/10.1007/s00440-022-01153-w},
}

\bib{foon-khos-09}{article}{
      author={Foondun, Mohammud},
      author={Khoshnevisan, Davar},
       title={Intermittence and nonlinear parabolic stochastic partial differential equations},
        date={2009},
        ISSN={1083-6489},
     journal={Electron. J. Probab.},
      volume={14},
       pages={no. 21, 548\ndash 568},
      review={\MR{2480553 (2010c:60183)}},
}

\bib{foon-khos-nual}{article}{
      author={Foondun, Mohammud},
      author={Khoshnevisan, Davar},
      author={Nualart, Eulalia},
       title={Instantaneous everywhere-blowup of parabolic {SPDE}s},
        date={2024},
        ISSN={0178-8051,1432-2064},
     journal={Probab. Theory Related Fields},
      volume={190},
      number={1-2},
       pages={601\ndash 624},
         url={https://doi-org.libraryisikolkata.remotexs.in/10.1007/s00440-024-01263-7},
      review={\MR{4797376}},
}

\bib{foon-khos-nual-local}{misc}{
      author={Foondun, Mohammud},
      author={Khoshnevisan, Davar},
      author={Nualart, Eulalia},
       title={On the local well-posedness of randomly forced reaction-diffusion equations with $l^2$ initial data and a superlinear reaction term},
        date={2025},
         url={https://arxiv.org/abs/2510.00214},
}

\bib{foon-khos-nual-exis}{article}{
      author={Foondun, Mohammud},
      author={Khoshnevisan, Davar},
      author={Nualart, Eulalia},
       title={On the well-posedness of stochastic partial differential equations with locally lipschitz coefficients},
        date={2026},
     journal={Journal of Theoretical Probability},
      volume={39},
      number={2},
       pages={23},
         url={https://doi.org/10.1007/s10959-025-01477-y},
}

\bib{foon-nual}{article}{
      author={Foondun, Mohammud},
      author={Nualart, Eulalia},
       title={The {O}sgood condition for stochastic partial differential equations},
        date={2021},
        ISSN={1350-7265,1573-9759},
     journal={Bernoulli},
      volume={27},
      number={1},
       pages={295\ndash 311},
         url={https://doi.org/10.3150/20-BEJ1240},
      review={\MR{4177371}},
}

\bib{foon-nual-wave}{article}{
      author={Foondun, Mohammud},
      author={Nualart, Eulalia},
       title={Non-existence results for stochastic wave equations in one dimension},
        date={2022},
     journal={Journal of Differential Equations},
      volume={318},
       pages={557\ndash 578},
         url={https://doi.org/10.1016/j.jde.2022.02.038},
}

\bib{geis-mant}{article}{
      author={Gei{\ss}, Christel},
      author={Manthey, Ralf},
       title={Comparison theorems for stochastic differential equations in finite and infinite dimensions},
        date={1994},
        ISSN={0304-4149},
     journal={Stochastic Process. Appl.},
      volume={53},
      number={1},
       pages={23\ndash 35},
         url={http://dx.doi.org/10.1016/0304-4149(94)90055-8},
      review={\MR{1290705 (95i:60050)}},
}

\bib{jose-ovha-she}{misc}{
      author={Joseph, Mathew},
      author={Ovhal, Shubham},
       title={Blowup for the multiplicative stochastic heat equation with superlinear drift},
        date={2026},
         url={https://arxiv.org/abs/2511.23403},
}

\bib{mile-sali}{misc}{
      author={Milesis, Dionysis},
      author={Salins, Michael},
       title={Global in time solutions to stochastic reaction-diffusion systems with superlinear reactions satisfying a triangular control of mass},
        date={2026},
         url={https://arxiv.org/abs/2604.06645},
}

\bib{muel-91}{article}{
      author={Mueller, Carl},
       title={Long time existence for the heat equation with a noise term},
        date={1991},
        ISSN={0178-8051},
     journal={Probab. Theory Related Fields},
      volume={90},
      number={4},
       pages={505\ndash 517},
         url={http://dx.doi.org/10.1007/BF01192141},
      review={\MR{1135557 (93e:60120)}},
}

\bib{muel}{article}{
      author={Mueller, Carl},
       title={On the support of solutions to the heat equation with noise},
        date={1991},
        ISSN={1045-1129},
     journal={Stochastics Stochastics Rep.},
      volume={37},
      number={4},
       pages={225\ndash 245},
      review={\MR{1149348 (93e:60122)}},
}

\bib{muel-00}{article}{
      author={Mueller, Carl},
       title={The critical parameter for the heat equation with a noise term to blow up in finite time},
        date={2000},
        ISSN={0091-1798},
     journal={Ann. Probab.},
      volume={28},
      number={4},
       pages={1735\ndash 1746},
         url={http://dx.doi.org/10.1214/aop/1019160505},
      review={\MR{MR1813841 (2002a:60104)}},
}

\bib{muel-sowe}{article}{
      author={Mueller, Carl},
      author={Sowers, Richard},
       title={Blow-up for the heat equation with a noise term},
        date={1993},
     journal={Probability Theory and Related Fields},
      volume={97},
      number={3},
       pages={287\ndash 320},
}

\bib{mytn-neum}{article}{
      author={Mytnik, Leonid},
      author={Neuman, Eyal},
       title={Pathwise uniqueness for the stochastic heat equation with {H\"older} continuous drift and noise coefficients},
        date={2015},
        ISSN={0304-4149},
     journal={Stochastic Processes and their Applications},
      volume={125},
      number={9},
       pages={3355\ndash 3372},
         url={https://www.sciencedirect.com/science/article/pii/S0304414915001106},
}

\bib{revu-yor}{book}{
      author={Revuz, Daniel},
      author={Yor, Marc},
       title={Continuous martingales and brownian motion},
     edition={3},
      series={Grundlehren der mathematischen Wissenschaften},
   publisher={Springer-Verlag},
     address={Berlin},
        date={1999},
      volume={293},
        ISBN={978-3-540-64325-8},
}

\bib{sali-3}{article}{
      author={Salins, M.},
       title={Existence and uniqueness for the mild solution of the stochastic heat equation with non-{L}ipschitz drift on an unbounded spatial domain},
        date={2021},
        ISSN={2194-0401,2194-041X},
     journal={Stoch. Partial Differ. Equ. Anal. Comput.},
      volume={9},
      number={3},
       pages={714\ndash 745},
         url={https://doi.org/10.1007/s40072-020-00182-7},
      review={\MR{4297238}},
}

\bib{sali-4}{article}{
      author={Salins, M.},
       title={Existence and uniqueness of global solutions to the stochastic heat equation with super-linear drift on an unbounded spatial domain},
        date={2021},
     journal={Stochastics and Dynamics},
      volume={22},
      number={5},
}

\bib{sali-2}{article}{
      author={Salins, Michael},
       title={Global solutions for the stochastic reaction-diffusion equation with super-linear multiplicative noise and strong dissipativity},
        date={2022},
        ISSN={1083-6489},
     journal={Electron. J. Probab.},
      volume={27},
       pages={Paper No. 12, 17},
         url={https://doi.org/10.1214/22-ejp740},
      review={\MR{4372099}},
}

\bib{sali}{article}{
      author={Salins, Michael},
       title={Global solutions to the stochastic reaction-diffusion equation with superlinear accretive reaction term and superlinear multiplicative noise term on a bounded spatial domain},
        date={2022},
        ISSN={0002-9947,1088-6850},
     journal={Trans. Amer. Math. Soc.},
      volume={375},
      number={11},
       pages={8083\ndash 8099},
         url={https://doi.org/10.1090/tran/8763},
      review={\MR{4491446}},
}

\bib{sali-crit}{article}{
      author={Salins, Michael},
       title={Solutions to the stochastic heat equation with polynomially growing multiplicative noise do not explode in the critical regime},
        date={2025},
     journal={The Annals of Probability},
      volume={53},
      number={1},
       pages={223\ndash 238},
         url={https://doi.org/10.1214/24-AOP1704},
}

\bib{sali-zhan-2025}{article}{
      author={Salins, Michael},
      author={Zhang, Yuyang},
       title={Nonexplosion for a large class of superlinear stochastic parabolic equations, in arbitrary spatial dimension},
        date={2025-10},
        ISSN={2194-041X},
     journal={Stochastics and Partial Differential Equations: Analysis and Computations},
      volume={14},
      number={3},
       pages={1489–1510},
         url={http://dx.doi.org/10.1007/s40072-025-00400-0},
}

\bib{sali-zhan}{misc}{
      author={Salins, Michael},
      author={Zhang, Yuyang},
       title={Positive probability of explosion for stochastic heat equation with superlinear accretive reaction term and polynomially growing multiplicative noise},
        date={2026},
         url={https://arxiv.org/abs/2605.11319},
}

\bib{shan-zhan-2}{article}{
      author={Shang, Shijie},
      author={Zhang, Tusheng},
       title={Stochastic heat equations with logarithmic nonlinearity},
        date={2022},
        ISSN={0022-0396,1090-2732},
     journal={J. Differential Equations},
      volume={313},
       pages={85\ndash 121},
         url={https://doi.org/10.1016/j.jde.2021.12.033},
      review={\MR{4362370}},
}

\bib{shan-zhan}{article}{
      author={Shang, Shijie},
      author={Zhang, Tusheng},
       title={Global well-posedness to stochastic reaction-diffusion equations on the real line {$\Bbb R$} with superlinear drifts driven by multiplicative space-time white noise},
        date={2023},
        ISSN={1083-6489},
     journal={Electron. J. Probab.},
      volume={28},
       pages={Paper No. 166, 29},
         url={https://doi.org/10.1214/23-ejp1057},
      review={\MR{4674636}},
}

\bib{wals}{incollection}{
      author={Walsh, John~B.},
       title={An introduction to stochastic partial differential equations},
        date={1986},
   booktitle={\'{E}cole d'\'et\'e de probabilit\'es de {S}aint-{F}lour, {XIV}---1984},
      series={Lecture Notes in Math.},
      volume={1180},
   publisher={Springer},
     address={Berlin},
       pages={265\ndash 439},
      review={\MR{876085 (88a:60114)}},
}

\end{biblist}
\end{bibdiv}
\end{document}